\documentclass{article}

\usepackage[T1]{fontenc}
\usepackage{lmodern}

\usepackage{amsmath}
\usepackage{amssymb}
\usepackage{amsthm}
\usepackage[all,cmtip]{xy}
\usepackage[margin=1in]{geometry}
\usepackage{graphicx}
\usepackage{booktabs}
\usepackage{rotating}
\usepackage{float}
\usepackage{array}
\usepackage[auth-sc]{authblk}

\usepackage{hyperref}
\hypersetup{colorlinks=true,linkcolor=blue,citecolor=blue,urlcolor=blue}

\title{Mapping class groups of simply connected $6$-manifolds with torsion-free homology}
\author[1]{Tenglin Hu}
\author[1]{Wancheng Liu}
\affil[1]{Academy of Mathematics and Systems Science, Chinese Academy of Sciences, Beijing 100190, China}

\newtheorem{thm}{Theorem}[section]
\newtheorem{lemma}{Lemma}[section]
\newtheorem{cor}{Corollary}[section]
\newtheorem{prop}{Proposition}[section]

\theoremstyle{definition}
\newtheorem{defn}{Definition}[section]
\newtheorem{eg}{Example}[section]
\newtheorem{nota}{Notation}[section]
\newtheorem{rmk}{Remark}[section]

\newtheorem*{ack}{Acknowledgements}

\newcommand{\m}{\mathrm{MCG}}
\newcommand{\z}{\mathbb Z}

\newcommand{\Torelli}{\mathcal{I}}
\newcommand{\KernM}{\mathcal{K}}
\newcommand{\free}{\mathrm{free}}
\newcommand{\Fr}{\operatorname{Fr}}
\newcommand{\nFr}{\Fr^{\nu}}
\newcommand{\SK}{\mathrm{Sk}}
\newcommand{\BSO}{B\mathrm{SO}}
\newcommand{\BSpin}{B\mathrm{Spin}}
\newcommand{\Spin}{\mathrm{Spin}}
\DeclareMathOperator{\Hom}{Hom}
\DeclareMathOperator{\Aut}{Aut}
\DeclareMathOperator{\Sym}{Sym}
\DeclareMathOperator{\Var}{Var}
\DeclareMathOperator{\KS}{KS}
\DeclareMathOperator{\Sign}{sign}
\DeclareMathOperator{\rank}{rank}
\DeclareMathOperator{\im}{im}
\DeclareMathOperator{\coker}{coker}
\DeclareMathOperator{\hofib}{hofib}
\DeclareMathOperator{\Cone}{Cone}
\DeclareMathOperator{\Sq}{Sq}
\DeclareMathOperator{\pr}{pr}
\DeclareMathOperator{\id}{id}
\DeclareMathOperator{\ExtId}{ex}
\DeclareMathOperator{\Tw}{De}
\DeclareMathOperator{\GL}{GL}
\DeclareMathOperator{\SO}{SO}
\DeclareMathOperator{\sympl}{Sp}
\DeclareMathOperator{\Diff}{Diff}
\DeclareMathOperator{\Th}{Th}
\DeclareMathOperator{\Hopf}{gh}

\newsavebox{\diagbox}
\newcommand{\widediag}[1]{%
	\begin{center}%
		\sbox{\diagbox}{$\displaystyle #1$}%
		\ifdim\wd\diagbox>0.95\linewidth
		\resizebox{0.95\linewidth}{!}{\usebox{\diagbox}}%
		\else
		\usebox{\diagbox}%
		\fi
\end{center}}

\begin{document}
	
	\maketitle
	
	\section{Introduction}
	Which diffeomorphisms of a manifold can be distinguished up to isotopy by their action on cohomology? For a closed, simply connected $6$-manifold $M$ with torsion-free homology, the cohomology ring and characteristic classes determine the oriented diffeomorphism type \cite{Wa66,Jup73,Zh01}. The action on cohomology, however, can leave many isotopy classes of diffeomorphisms undetected.

	Fix an embedded disk $D\subset M$. We study the mapping class group $\m(M,D)$ of diffeomorphisms that fix $D$ pointwise, with isotopies subject to the same condition. Fixing a disk allows us to extend diffeomorphisms over connected sums by the identity. The Torelli group $\Torelli(M,D)$ consists of the classes that act trivially on integral cohomology. Within it, we consider the subgroup $\KernM(M,D)$ of classes that also act trivially on the third homotopy group of the oriented frame bundle of the stable normal bundle of $M$. The quotient $\Torelli(M,D)/\KernM(M,D)$ measures what the action on frames detects beyond cohomology.

	In higher dimensions, Kreck \cite{Kre79} studied isotopy classes of diffeomorphisms of highly connected, almost parallelizable manifolds. In dimension six, Kreck and Su \cite{KreSu} computed the mapping class group when $H^2(M)\cong\z$ and a generator has nonzero cube. We extend their approach to arbitrary second Betti number and allow the triple cup product to vanish. Our main theorem describes $\m(M,D)$ by exact sequences whose terms are computed from the cohomology ring and characteristic classes of $M$. A variation homomorphism records the behavior of cup products and the first Pontryagin class on mapping tori. On $\KernM(M,D)$ we define a generalized Kreck--Stolz invariant with values in a quotient of lattices. We determine its image by constructing explicit Dehn twists.

	In particular, $\KernM(M,D)$ can have positive rank. For $n=b_2(M)$, the sharp upper bound is $n^2(n^2-1)/12$, attained by the connected sum of $n$ copies of $S^2\times S^4$. Since the surjection $\KernM(M,D)\to\KernM(M)$ has finite kernel, the same rank bounds hold for $\KernM(M)$. We also prove homological stability under connected sum with $S^3\times S^3$. In each fixed degree, extension by the identity induces an isomorphism on the integral homology of $\m(M\#r(S^3\times S^3),D)$ for all sufficiently large $r$.
	\section{Notation and main results}\label{setting}

	Throughout, manifolds are smooth and oriented, and vector bundles are oriented. We write $M$ for a simply connected $6$-manifold with torsion-free homology and abbreviate $H_i(M;\z)$ and $H^i(M;\z)$ to $H_i$ and $H^i$, respectively.

	For a vector bundle $\eta$, let $\Fr(\eta)$ and $\nFr(\eta)$ denote the oriented frame bundles of $\eta$ and its stable normal bundle, respectively. For a manifold $N$, we write $\Fr(N)$ and $\nFr(N)$ for the corresponding bundles of $TN$.

	For a manifold $N$, the mapping class group $\m(N)$ consists of isotopy classes of self-diffeomorphisms of $N$. The group $\m(N)$ acts on $H^*(N)$ by sending $f\in \m(N)$ to $(f^*)^{-1}$ and acts naturally on $\pi_3(\nFr(N))$. The Torelli group $\Torelli(N)$ is the kernel of the action $\rho_H:\m(N)\curvearrowright H^*(N)$. We define $\KernM(N)$ to be the kernel of $\rho_{\mathrm{Fr}}:\Torelli(N)\curvearrowright\pi_3(\nFr(N))$. Both groups are normal in $\m(N)$.

	For $X\subset N$, let $\m(N,X)$ denote the group of isotopy classes of self-diffeomorphisms of $N$ that fix $X$ pointwise, where the isotopies also fix $X$ pointwise. We define $\Torelli(N,X)$ and $\KernM(N,X)$ as the respective preimages of $\Torelli(N)$ and $\KernM(N)$ under the forgetful map $\m(N,X)\to\m(N)$.

	We regard $\BSO$ as the colimit of the oriented Grassmannians $\bar{G}_k(\mathbb{R}^\infty)$. Write $w=\sum_i w_i$, $v=\sum_i v_i$, and $p=\sum_i p_i$ for the universal characteristic classes, with $w_i,v_i\in H^i(\BSO;\z_2)$ and $p_i\in H^{4i}(\BSO)$. For a space equipped with a map $q_X:X\to \BSO$, we also write $p_i$ for $q_X^*p_i\in H^{4i}(X)$ and similarly for $w_i$ and $v_i$. We denote the corresponding bordism group by $\Omega_*(X,q_X)$ \cite{Stong}.

	We sometimes write $A=B$ when a preferred isomorphism identifies $A$ with $B$. We take the Eilenberg--Mac Lane space $K(G,n)$ to be pointed and equipped with a specified isomorphism $\pi_n(K(G,n))=G$.

	For an abelian group $A$, write $A^\vee$ for $\Hom_\z(A,\z)$. Write $A_{\free}=A/\operatorname{Tor}(A)$ for its torsion-free quotient. If $A$ is finitely generated, evaluation gives $A^{\vee\vee}=A_{\free}$. Let $\Gamma^i(-)$ denote the divided power functor. For a finitely generated free abelian group $A$, we have the following natural isomorphisms (Proposition~\ref{HK4} in the appendix).
	\begin{gather*}
		H^{2i}(K(A,2))=\Sym^i A^\vee\\
		H_{2i}(K(A,2))=(H^{2i}(K(A,2)))^\vee=\Gamma^i A\\
		H^{4i}(K(A,4))_{\free}=\Sym^i A^\vee\\
		H_{4i}(K(A,4))_{\free}=(H^{4i}(K(A,4)))^\vee=\Gamma^i A
	\end{gather*}

	We denote the product and coproduct of maps in a category by $(\ ,\ )$ and $\langle\ ,\ \rangle$, respectively, and use $\times$ or $\oplus$ for direct sums of maps.

	Let $g_M:M\to \BSO$ be the normal Gauss map of $M$. The third stage of its Moore--Postnikov tower gives a factorization $M\xrightarrow{g}B_2\xrightarrow{q}\BSO$ representing the normal $2$-type of $M$. The universal Stiefel--Whitney class $w_4$ induces, via $q$, a map $w_{4*}:H_4(B_2)\to\z_2$. By Wu's formula, $g_M^*w_4=w_4(TM^\perp)=v_4(TM)=0$. Hence this map descends to a homomorphism $w_{4*}:H_4(B_2)/g_*H_4\to\z_2$. The class $w_2(M)$ determines $B_2$ uniquely, and $H_i(B_2)$ is free for $i\leq 5$ (Proposition~\ref{HB2}).

	We introduce a lattice $\mathcal{L}_M\subset \Gamma^2H_4(B_2)$ that will be used to describe $\KernM(M,D)$. Its definition involves the following data.
	\begin{enumerate}
		\item Set $B:=B_2\times K(H_4,4)$ and $\ q_B=q\circ \pr_1:B\to \BSO$.
		\item Set $\Omega_8(B,q_B)_0:=\{[N,f]\in \Omega_8(B,q_B):\Sign(N)=0\}$.
		\item The Hurewicz map $h_{\Omega}:\Omega_8(B,q_B)\to H_8(B)_{\free}$ sends $[N,f]$ to $f_*[N]$.
		\item The dual of the cup product is the map $\cup_*:H_8(B)_{\free}\to \Gamma^2H_4(B)$.
		\item Define $\ell_{M*}:H_4(B_2)\oplus H_4\to H_4(B_2)$ by $(x,y)\mapsto x-g_* y$. The K\"unneth formula gives $H_4(B)=H_4(B_2)\oplus H_4$, so we may regard this map as $\ell_{M*}:H_4(B)\to H_4(B_2)$.
	\end{enumerate}

	We define $\mathcal{L}_M\subset \Gamma^2H_4(B_2)$ to be the image of the composite
	\[\xymatrix{\Omega_8(B,q_B)_0\ar[r]^{h_\Omega}&H_8(B)_{\free}\ar[r]^{\cup_*}& \Gamma^2H_4(B)\ar[r]^{\Gamma^2\ell_{M*}}& \Gamma^2H_4(B_2)}.\] Apart from $\Gamma^2 \ell_{M*}$, all the terms in this composite are uniquely determined by $w_2(M)$. We can now state our main theorem.
	\pagebreak[3]

	\begin{thm}\label{Mth}
		Let $M$ be a closed, simply connected $6$-manifold with torsion-free homology, and let $D\subset M$ be an embedded copy of $D^6$.
		\begin{enumerate}
			\item There are exact sequences
			\begin{gather*}
                1\longrightarrow\Torelli(M,D)\longrightarrow\m(M,D)
                \xrightarrow{\rho_H}\Aut^+(H^*)^{w_2,p_1}\longrightarrow 1,\\
                1\longrightarrow\KernM(M,D)\longrightarrow\Torelli(M,D)
                \xrightarrow{\Var}\Hom(H_3,H_4(B_2)/g_*H_4)
                \xrightarrow{w_{4*}}\Hom(H_3,\z_2)\longrightarrow 1,
            \end{gather*}
            and an injective homomorphism
			\[ \KS:\KernM(M,D)\to \Gamma^2H_4(B_2)/\mathcal{L}_M. \]

			\item The image of $\KS$ is the quotient by $\mathcal{L}_M$ of the subgroup
			\begin{gather*}
				\mathcal{J}:=\{z\in \Gamma^2H_4(B_2):\\
				\langle xy(p_1-w^2-2xy),\ z\rangle\in 4\z,\quad
				\langle(p_1-w^2)^2,\ z\rangle\in 32\z ,\ \\
				\forall x,y,w\in H^2,\ \ w\equiv w_2\pmod 2\ \}
			\end{gather*}
			\item The image of $\Omega_8(B,q_B)_0$ under $h_\Omega$ is the subgroup
			\begin{gather*}
				\Omega_0:=\{V\in H_8(B)_{\free}:\ \\
				\langle xyz(x+y+z-w),\ V\rangle\in 2\z,\quad
                \langle(p_1-w^2-2\alpha)\alpha,V\rangle\in 4\z,\\
                \langle e^{w/2}\hat A((1+p_1+p_2+\cdots)^{-1}),V\rangle\in\z,\quad \langle L((1+p_1+p_2+\cdots)^{-1}),V\rangle=0,\\
				\forall x,y,z,w\in H^2,\ \alpha\in H^4,\ \ w\equiv w_2\pmod 2\}
			\end{gather*}
		\end{enumerate}
		Here $\Aut^+(H^*)^{w_2,p_1}$ denotes the group of graded ring automorphisms of $H^*$ that fix $w_2$, $p_1$, and $[M]$. We identify $H^2=H^2(B_2)=H^2(B)$ and regard $H^4$ as a subgroup of $H^4(B)$ via the decomposition $B=B_2\times K(H_4,4)$.
	\end{thm}

	We define $\Var$ in Section~\ref{variation} and $\KS$ in Section~\ref{K-S inv}. Theorems~\ref{act} and~\ref{act2} describe the actions $\Aut(H^*)^{w_2,p_1}\curvearrowright \coker(\Var)$ and $\m(M,D)/\KernM(M,D)\curvearrowright \KernM(M,D)$ induced by conjugation.
	\begin{rmk}\label{Mpro} $\ $
		\begin{enumerate}
			\item Let $c\in H^2$ be a lift of $w_2(M)$, let $L_c:K(H_2,2)\to \BSO$ classify the complex line bundle over $K(H_2,2)$ with $c_1(L_c)=c$, and let $\gamma_{\Spin}:\BSpin\to \BSO$ be the canonical projection. Section~\ref{B2} constructs a fiber homotopy equivalence $(s_c,\iota_2)$ from $(B_2,q)$ to $(\BSpin\times K(H_2,2), \gamma_{\Spin}\times L_c)$.

			\item The group $\KernM(M,D)$ is generated by Dehn twists (Definition~\ref{dehntwist}). The proof of Theorem~\ref{Mth22} describes how to generate $\KernM(M,D)$ by such twists.

			\item Choosing bases of $H^2$ and $H^4$ yields coordinate descriptions of Theorem~\ref{Mth}(2) and~(3) (Theorems~\ref{Mth2} and~\ref{Mth3}). In particular, $\mathcal{J}\subset\Gamma^2H_4(B_2)$ is a lattice of full rank, and $\Omega_0\subset H_8(B)_{\free}$ has corank~$1$.

		\end{enumerate}
	\end{rmk}
	The computation of the successive quotients in the filtration $\KernM(M,D)\subset \Torelli(M,D)\subset \m(M,D)$ thus reduces to elementary algebra. In particular, we obtain the following bounds.
	\begin{cor}
		The group $\KernM(M,D)$ is finitely generated and abelian. For $n=b_2(M)$, we have \[\frac{n(n^3-6n^2-13n-18)}{12}\leq \rank \KernM(M,D)\leq \frac{(n^2-1)n^2}{12}.\]
		The upper bound is attained when $M=\#_n(S^2\times S^4)$.
	\end{cor}
	To the best of our knowledge, previous computations for this class of manifolds have been confined to small Betti numbers, and none has yielded an infinite group $\KernM(M,D)$ (see, for example, \cite{KreSu,Hu26}).

	The relation between $\m(M,D)$ and $\m(M)$ is summarized in the following remark.
	\begin{rmk} Let $i_f:\m(M,D)\to \m(M)$ be the forgetful map, and let $\Aut(H^*)^{w_2,p_1}$ denote the group of graded ring automorphisms of $H^*$ that fix $w_2$ and $p_1$.
		\begin{enumerate}
			\item Wall \cite{Wa63} gives the exact sequence
			\[\xymatrix{\z_2\ar[r]&\m(M,D)\ar[r]^{i_f}&\m(M)\ar[r]^{\deg}&\{\pm 1\}^{\times}}\]
			\item $\rho_H:\m(M)\to \Aut(H^*)^{w_2,p_1}$ is surjective.
			\item Suppose that $M$ admits an $S^1$-action with a fixed point $p$ at which the isotropy representation represents a nontrivial element of $\pi_1(\GL(T_pM))$ \cite{KreSu}, or that $M$ is nonspin (Proposition~\ref{MCGD}). Then $i_f$ is injective.

			\item In general, $i_f$ need not be injective. Examples include certain $\mathbb{C}P^1$-bundles over $\mathbb{C}P^2$ \cite{Hu26}, in particular the projective bundle $\mathbb{P}(T\mathbb{C}P^2)$.
		\end{enumerate}
	\end{rmk}

	The following examples are direct applications of Theorem~\ref{Mth}.
	\begin{eg}$\ $
		\begin{enumerate}
			\item We have an exact sequence
			\widediag {\xymatrix{1\ar[r]&\Torelli(S^2\times S^2\times S^2)\ar[r]&\m(S^2\times S^2\times S^2)\ar[r]&S_2\wr S_3\ar[r]&1}}
			where
			\[ \Torelli(S^2\times S^2\times S^2)\cong \z^6_2\oplus\z^3_{12}\oplus \z_{28} \]
			and $S_2\wr S_3$ is generated by reflections and permutations of the $S^2$ factors.

			\item We have an exact sequence
			\widediag{\xymatrix{
					1\ar[r]&\Torelli(\#_n(S^2\times S^4))
					\ar[r]&\m(\#_n(S^2\times S^4))
					\ar[r]&\GL_n(\z)\times\{\pm1\}
					\ar[r]&1}}
			where
			\[ \Torelli(\#_n(S^2\times S^4))\cong \mathbb Z^{\,n^2(n^2-1)/12}
			\oplus\mathbb Z_2^{\,n+\binom n2+\binom n3}
			\oplus\mathbb Z_6^{\binom n2}
			\oplus\mathbb Z_{12}^n\oplus\mathbb Z_{28} \]
		\end{enumerate}
	\end{eg}

	Let $U\subset N$ be a regular domain in a manifold $N$, and let $f\in \m(U,\partial)$. Extending $f$ by the identity gives the class $\ExtId(f)\in \m(N,\partial)$ represented by
	\[ \ExtId(f)(p)=\begin{cases}
		p\ &p\notin U\\
		f(p)\ &p\in U
	\end{cases} \]
	In particular, identifying $\m(M,D)$ with $\m(M-\operatorname{int}D,\partial)$, we obtain stabilization homomorphisms by extension by the identity
	\[ \ExtId_n:\m(M\#n(S^3\times S^3),D)\to \m(M\#(n+1)(S^3\times S^3),D). \] Theorem~\ref{Mth} has the following consequence.
	\begin{cor}
		The system
		\[ \ExtId_n:\m(M\#n(S^3\times S^3),D)\to \m(M\#(n+1)(S^3\times S^3),D) \]
		obtained by extension by the identity satisfies homological stability.
	\end{cor}

	\section{The normal \texorpdfstring{$2$-type of $M$}{2-type of M}}
	\subsection{Normal \texorpdfstring{$k$}{k}-types}

	\begin{defn}[\cite{Kre99}]
		Let $q_X:X\to \BSO$ be a fibration and $N$ an oriented manifold.
		\begin{enumerate}
			\item A normal smoothing of $N$ in $(X,q_X)$ consists of an embedding $i:N\to\mathbb R^K\subset\mathbb R^\infty$ and a lift $\hat g_N:N\to X$ of its normal Gauss map $g_N:N\to \BSO$. If the pair $(X,N)$ is $(k+1)$-connected, we call $(i,\hat g_N)$ a normal $k$-smoothing.
			\item Two normal smoothings $(i_\alpha,\hat{g}_\alpha)_{\alpha\in\{1,2\}}$ of $N$ in $(X,q_X)$ are equivalent if an isotopy $N\times I\to \mathbb{R}^L\subset\mathbb{R}^\infty$ connects the embeddings and a lift $\hat{g}_{N\times I}:N\times I\to X$ of the normal Gauss map $g_{N\times I}:N\times I\to \BSO$ of this isotopy connects the given lifts.
			\item We call $(X,q_X)$ a normal $k$-type of $N$ if there exists a normal $k$-smoothing of $N$ in $(X,q_X)$ and $\pi_i(\BSO,X)$ vanishes for $i\geq k+2$.
		\end{enumerate}
	\end{defn}

	\begin{nota}
		Henceforth, a normal smoothing means an equivalence class of normal smoothings. When we write that $\hat{g}_N:N\to X$ is a normal smoothing of $N$ in $(X,q_X)$, we implicitly choose an embedding $i_{\hat{g}_N}:N\to \mathbb{R}^\infty$.
	\end{nota}

	Suppose that $(X,q_X)$ is a normal $k$-type of $N$. By Whitney's embedding theorem, equivalence classes of normal $k$-smoothings in $(X,q_X)$ correspond bijectively to fiber homotopy classes of lifts of the normal Gauss map of any fixed embedding that are normal $k$-smoothings \cite{Stong}. Let $\Aut(X,q_X)$ denote the topological monoid of fiber homotopy self-equivalences of $q_X:X\to \BSO$. The group $\pi_0(\Aut(X,q_X))$ acts on these classes by composition. Obstruction theory shows that this action is free and transitive \cite{Kre99}.\label{class-nks}

	Moore--Postnikov theory implies that the normal $k$-type of a manifold is unique up to fiber homotopy equivalence.

	\subsection{Structure of the normal 2-type of \texorpdfstring{$M$}{M}}\label{B2}

	We construct the normal $2$-type of $M$ as a pullback. We also use $w_2\in H^2(\BSO;\z_2)$ and $w_2(M)\in H^2(M;\z_2)$ to denote the corresponding fibrations $w_2:\BSO\to K(\z_2,2)$ and $w_2(M):K(H_2,2)\to K(\z_2,2)$. Let $B_2$ be the pullback of $w_2(M)$ along $w_2$, as in the following diagram.
	\widediag{\xymatrix{\ast\ar[r]\ar[d]&F\ar[r]^=\ar[d]&F\ar[d]\\\BSpin\ar[r]^{f_{\Spin}}\ar[d]^=&B_2\ar[r]^{\iota_2}\ar[d]^{q}&K(H_2,2)\ar[d]^{w_2(M)}\\\BSpin\ar[r]&\BSO\ar[r]^{w_2}&K(\z_2,2)}}\label{defB2}
	Here $\iota_2$ and $q$ are the pullback projections, and $f_{\Spin}:\BSpin\to B_2$ is the inclusion of the homotopy fiber of $\iota_2$. The homotopy fiber $F$ of $w_2(M):K(H_2,2)\to K(\z_2,2)$ is given by
	\[ F=\begin{cases}
		K(\ker(w_2),2), &w_2(M)\neq 0\\
		K(\z_2,1)\times K(H_2,2)&w_2(M)=0
	\end{cases} \]

	The universal property of the pullback gives a map $g:M\to B_2$ such that $q\circ g$ is the normal Gauss map of $M$ and $\iota_2\circ g$ induces the identity on $H_2$. Since $\pi_i(\BSpin)=\pi_{i+1}(K(H_2,2),B_2)$, the pair $(K(H_2,2),B_2)$ is $4$-connected. It follows that $(B_2,M)$ is $3$-connected. Together with the coconnectivity of $F$, this gives the following result.

	\begin{prop}
		The map $q:B_2\to \BSO$ is a normal $2$-type of $M$, and $g:M\to B_2$ is a normal $2$-smoothing.
	\end{prop}

	We therefore identify $H_2=H_2(B_2)$ and $H^2=H^2(B_2)$. Obstruction theory gives the following description of the automorphism group.
	\begin{prop}\label{haut}
		The map $H_2(-):\pi_0(\Aut(B_2,q))\to \GL_\z(H_2)^{w_2}$ is an isomorphism.
	\end{prop}
	\begin{proof}
		The only obstruction $\operatorname{ob}(f)$ to a fiber homotopy from a representative of $[f]\in \pi_0(\Aut(B_2,q))$ to $\id$ lies in $H^2(B_2;\pi_2(F))=\Hom(H_2,\pi_2(F))$. Explicitly,
		\[ \operatorname{ob}(f)=H_2(f)-\id\in \begin{cases}
			\Hom(H_2,\ker(w_2)), &w_2(M)\neq 0\\
			\Hom(H_2,H_2) &w_2(M)=0
		\end{cases} \]
		This proves injectivity. For any $h\in \GL_\z(H_2)^{w_2}$, the following diagram commutes, so surjectivity follows from the universal property of the pullback.
		\widediag{\xymatrix{&B_2\ar[r]^{h\circ \iota_2}\ar[d]^{q}&K(H_2,2)\ar[d]^{w_2(M)}\\&\BSO\ar[r]^{w_2}&K(\z_2,2)}}
	\end{proof}

	Let $\gamma_{\SO}$ be the universal bundle over $\BSO$ and $L_c$ a complex line bundle over $K(H_2,2)$ with $c:=c_1(L_c)\equiv w_2(M) \pmod{2}$. By the definition of $B_2$, the bundle $q^*\gamma_{\SO}-\iota_2^*L_c$ admits a spin structure $s_c:B_2\to \BSpin$, which is a section of $f_{\Spin}:\BSpin\to B_2$ up to homotopy. A calculation on homotopy groups shows that $(s_c,\iota_2):B_2\to \BSpin\times K(H_2,2)$ is a homotopy equivalence.

	Let $\gamma_{\Spin}$ be the universal bundle over $\BSpin$ and let $\pr_c:\BSpin\times K(H_2,2)\to \BSO$ classify $\gamma_{\Spin}\times L_c$. Since $\pr_c^*(s_c,\iota_2)^*\gamma_{\SO}=q^*\gamma_{\SO}$, we may identify $(B_2,q)$ with $(\BSpin\times K(H_2,2),\pr_c)$ via $(s_c,\iota_2)$.\label{prc}
	\begin{rmk}
		Although $\gamma_{\SO}$ and $\gamma_{\Spin}$ are stable bundles, the $H$-space structure on $\BSO$ allows us to perform the usual vector bundle operations on them.
	\end{rmk}

	Define $\iota_2/p_i:H_{4i+2j}(B_2)\to \Gamma^jH_2$ by $\iota_2/p_i(x)=\iota_{2*}(p_i\cap x)$ and define $\iota_2/w_i:H_{i+2j}(B_2)\to \Gamma^jH_2\otimes \z_2$ analogously. The preceding identification gives the following description.

	\begin{prop}\label{HB2}
		The homology groups of $B_2$ in degrees $1$ through $8$ are as follows.
		\begin{enumerate}
			\item $H_1(B_2)=H_3(B_2)=H_5(B_2)=H_7(B_2)=0$
			\item $H_2(B_2)=H_2$
			\item $(p_1,\iota_{2*}):H_4(B_2)\to \z\oplus \Gamma^2H_2$ is injective, with image
			\[ \{(x,y)\in \z\oplus \Gamma^2H_2:x\equiv w^2_2(y) \pmod{2}\}. \]
			\item $(w_6,\iota_2/p_1,\iota_{2*}):H_6(B_2)\to \z_2\oplus H_2\oplus \Gamma^3H_2$ is injective, with image
			\[ \{(x,y,z)\in \z_2\oplus H_2\oplus \Gamma^3H_2:y\equiv w^2_2\cap z \pmod{2}\}. \]
			\item $(p^2_1,p_2,\iota_2/w_6,\iota_2/p_1,\iota_{2*}):H_8(B_2)\to \z^2\oplus H_2\otimes \z_2\oplus \Gamma^2H_2\oplus \Gamma^4H_2$ is injective, with image
			\[ \{(r,s,x,y,z)\in \z^2\oplus H_2\otimes \z_2\oplus \Gamma^2H_2\oplus \Gamma^4H_2: \]
			\[ y\equiv w^2_2\cap z \pmod{2},\ r+2c^2y+c^4z\equiv 0 \pmod{4}, \]
			\[ r-2c^2y+c^4z\equiv 4s \pmod{8} \]
			\[\forall c\in H^2,\ c\equiv w_2 \pmod{2} \}. \]

		\end{enumerate}
	\end{prop}
	\begin{proof}
		Identify $(B_2,q)$ with $(\BSpin\times K(H_2,2),\pr_c)$ via $(s_c,\iota_2)$. The result follows from the K\"unneth formula and the computation of $H_i(\BSpin)$ in Proposition~\ref{HBSpin} of the appendix.
	\end{proof}

	This proposition implies the first assertion of Remark~\ref{Mpro}.

	\subsection{The action on cohomology}

	We now study the action of $\m(M,D)$ on $H^*(M)$ and prove the first exact sequence in Theorem~\ref{Mth}.

	The next proposition is essentially a consequence of the classification results of Jupp \cite{Jup73} and Zhubr \cite{Zh01}. For completeness, we give a proof using modified surgery \cite{Kre99}.
	\begin{prop}\label{cla-6}
		Let $M_1$ and $M_2$ be closed, simply connected $6$-manifolds with torsion-free homology and the same Euler characteristic. Let $\hat{g}_\alpha:M_\alpha\to X,\ \alpha\in\{1,2\}$ be normal $2$-smoothings in $(X,q_X)$. There exists an orientation-preserving diffeomorphism $f:M_1\to M_2$ such that $\hat{g}_1$ is equivalent to $\hat{g}_2\circ f$ if and only if $[M_1,\hat{g}_1]=[M_2,\hat{g}_2]\in \Omega_6(X,q_X)$.
	\end{prop}
	\begin{proof}
		If $\hat{g}_1$ is equivalent to $\hat{g}_2\circ f$ for some diffeomorphism $f:M_1\to M_2$, then the two smoothings are bordant by definition.

		Conversely, suppose that $[M_1,\hat{g}_1]=[M_2,\hat{g}_2]\in \Omega_6(X,q_X)$. By \cite[Theorem~5]{Kre99}, there exists an $(X,q_X)$-bordism between $(M_1,\hat{g}_1)$ and $(M_2,\hat{g}_2)$ that is an $s$-cobordism. The $s$-cobordism theorem gives the desired diffeomorphism.
	\end{proof}

	To establish the first exact sequence in Theorem~\ref{Mth}, we now consider $\Omega_6(B_2,q)$.

	\begin{lemma}\label{6-inj}
		The Hurewicz map $h:\Omega_6(B_2,q)\to H_6(B_2)_{\free},\ [N,g_N]\mapsto g_{N*}[N]$ is injective.
	\end{lemma}
	\begin{proof}
		See Appendix~\ref{p6-inj}.
	\end{proof}

	Write $H^{k*}:=\oplus_i H^{ki}\subset H^*$ for the graded subring of $H^*$ in degrees divisible by $k$. By Wall's splitting theorem \cite{Wa66}, we may write $M\cong M_0\#r(S^3\times S^3)$ for some closed $6$-manifold $M_0$ with $H_3(M_0)=0$. Thus $H^{2*}=H^*(M_0)$, $H^{3*}=H^*(r(S^3\times S^3))$, and $H^*=H^*(M_0)\oplus \widetilde{H}^*(r(S^3\times S^3))/\{[M_0]-[r(S^3\times S^3)]\}$. This gives the following fiber product diagram.
	\widediag{\xymatrix{\Aut(H^*)^{w_2,p_1}\ar[r]\ar[d]&\Aut(H^{3*})\ar[d]^{\deg}\\\Aut(H^{2*})^{w_2,p_1}\ar[r]^{\deg}&\{-1,1\}}}
	In particular, we obtain the exact sequence
	\[ 0\to \sympl(H^3;\z)\to \Aut(H^*)^{w_2,p_1}\to \Aut(H^{2*})^{w_2,p_1}\to 0. \] We use this sequence to prove the following theorem.

	\begin{thm}\label{AutH}
		The map $\rho_H:\m(M)\to \Aut(H^*)^{w_2,p_1}$ is surjective.
	\end{thm}
	\begin{proof}
		It suffices to realize the elements of the two outer groups in the preceding short exact sequence by diffeomorphisms of $M$.

		For the group on the left, Kreck \cite{Kre79} proved that $\m(r(S^3\times S^3),D)\to \sympl(H^3;\z)$ is surjective. Extending by the identity therefore realizes every element of $\sympl(H^3;\z)$ by a diffeomorphism of $M$.

		For the group on the right, take $f_h\in \Aut(H^{2*})^{w_2,p_1}$. By Proposition~\ref{haut}, there exists $[\hat{f}]\in\pi_0(\Aut(B_2,q))$ such that $H^2(\hat{f})=f_h^{-1}|_{H^2}$. Since $f_h\in \Aut(H^{2*})^{w_2,p_1}$, Proposition~\ref{HB2} gives $\hat{f}_* g_*[M]=\deg(f) g_*[M]\in H_6(B_2)_{\free}$. Lemma~\ref{6-inj} then yields $[M,\hat{f}\circ g]=[\deg(f)M, g]\in\Omega_6(B_2,q)$. By Proposition~\ref{cla-6}, there is an orientation-preserving diffeomorphism $f:M\to M$ such that $g\circ f$ is equivalent to $\hat{f}\circ g$. Poincar\'e duality shows that $f$ realizes $f_h$.
	\end{proof}

	\section{Variation of the first Pontryagin class and cup products}
	\subsection{The variation homomorphism}\label{variation}

	For $f\in \m(M)$, let $M_f:=M\times I/\{(x,0)\sim(f(x),1)\}$ be the mapping torus of $f$. The projection $M\times I\to I$ makes $M_f$ a smooth fiber bundle over $S^1$ with fiber $M$.

	We call a normal smoothing $g_f:M_f\to B_2$ compatible with $f$ if $g_f|_{M\times\{0\}}=g$. The mapping torus $M_f$ admits such a smoothing if and only if $f\in \ker\{\m(M)\to \Aut(H^{2*})\}$. Set $\bar S_M=H_4(B_2)/g_* H_4$. For a compatible normal smoothing $g_f:M_f\to B_2$ of $f\in \Torelli(M)$, consider the commutative diagram
	\widediag{\xymatrix{H_4\ar[r]\ar[d]^{=}&H_4(M_f)\ar[r]\ar[d]^{g_{f*}}&H_4(M_f,M)\ar[r]^{0}\ar[d]&H_3\ar[d]^{=}\\H_4\ar[r]^{g}&H_4(B_2)\ar[r]&H_4(B_2,M)\ar[r]^{\partial_*}&H_3.}}
	This diagram defines a homomorphism
	\[ \Var(f,g_f):H_3=H_4(M\times I,M\times \partial I)=H_4(M_f,M)\to H_4(B_2)/g_* H_4=\bar S_M \]
	Thus $\Var(f,g_f)\in \Hom(H_3,\bar S_M)$. Since $\Sq^4=0:H^2(M;\z_2)\to H^6(M;\z_2)$, Wu's formula gives $g^*w_4=v_4(M)=0$. Hence $w_4\in H^4(B_2;\z_2)$ induces a surjection $w_{4*}:\bar S_M\to\z_2$. Denote its kernel by $S_M$. Similarly, $\Sq^4=0:H^3(M_f;\z_2)\to H^7(M_f;\z_2)$ implies $g^*_fw_4=v_4(M_f)=0$, so
	\[ \Var(f,g_f)\in \Hom(H_3,S_M)\subset \Hom(H_3,\bar S_M). \] \label{var}

	\begin{rmk}
		The homomorphism $\Var(f,g_f)$ generalizes $\bar{v}_{x,p}(f)$ of Kreck and Su \cite{KreSu}. The argument above gives a different proof of a generalization of \cite[Lemma~4.4]{KreSu}. In particular, Lemmas~4.2--4.4 of \cite{KreSu} do not by themselves imply the equality $\im\hat{v}_{x,p}=(H\times 2H)/\Delta_{d,2k}$ asserted on p.~21 of that paper. The generalization above fills this gap.
	\end{rmk}

	To prove that $\Var(f,g_f)$ is independent of the choice of $g_f$ and defines a surjection $\Var:\Torelli(M)\to H^3(M;S_M)$, we compare it with
	\[ df^\perp_*-\id_*:\pi_3(\nFr(M))\to \pi_3(\nFr(M)). \]
	Here $df^\perp$ is defined by $df\oplus df^\perp\simeq f\times \id_{\mathbb{R}^\infty}$.

	By Whitney's embedding theorem and the tubular neighborhood theorem, there are $\mathbb{R}^4$-bundles $\{\xi_i\}_{i=1}^{b_2}$ over $S^2$ and pairwise disjoint embeddings $d(\xi_i):D(\xi_i)\to M$ such that the classes $\{d(\xi_i)_*[S^2]\}_{i=1}^{b_2}$ form a basis of $H_2$. Joining their images by arcs gives an embedding $\SK_2:\#_\partial D(\xi_i)\to M$.\label{sk2} We also write $\SK_2$ for its image.

	\begin{prop}
		If $f\in \Torelli(M)$, then $df^\perp_*$ fixes $\ker\{\pi_3(\nFr(M))\to H_3\}$ pointwise.
	\end{prop}
	\begin{proof}
		Since $H_2(\SK_2)=H_2$ and $H_3(\SK_2)=0$, we have the following commutative diagram.
		\widediag{\xymatrix{\pi_3(\nFr(\SK_2))\ar[r]\ar[d]&\pi_3(\nFr(M))\ar[r]\ar[d]&\pi_3(\nFr(M),\nFr(\SK_2))\ar[d]^=\\
				\pi_3(\SK_2)\ar[r]\ar[d]&\pi_3(M)\ar[r]\ar[d]&\pi_3(M,\SK_2)\ar[d]^=\\
				H_3(\SK_2)\ar[r]^0&H_3\ar[r]^=&H_3(M,\SK_2)}}
		We can therefore identify $\pi_3(\nFr(M))\to \pi_3(\nFr(M),\nFr(\SK_2))$ with the composite $\pi_3(\nFr(M))\to H_3$ in the middle column, and $\im\{\pi_3(\nFr(\SK_2))\to \pi_3(\nFr(M))\}$ with $\ker\{\pi_3(\nFr(M))\to H_3\}$.

		Since the gauge group of $\xi_i$ is connected and $f\in \Torelli(M)$, we may assume that $f|_{\SK_2}=\id$. The assertion follows.
	\end{proof}

	Wall's splitting theorem \cite{Wa66} implies that $\pi_3(\nFr(M))\to H_3$ is surjective. Since $f\in \Torelli(M)$ acts trivially on both $\ker\{\pi_3(\nFr(M))\to H_3\}$ and $H_3$, the difference $df^\perp_*-\id$ induces a well-defined homomorphism
	\[d(-)^\perp_*-\id:\Torelli(M)\to \Hom(H_3, \ker\{\pi_3(\nFr(M))\to H_3\}).\] Since $\nFr(M)$ is a simple space, the choice of basepoint is immaterial. We will show that this homomorphism agrees with $\Var(-)$.

	Before studying $\Var$ further, we fix notation in a more general setting. For a based map $g:X\to Y$, we define relative homology as $H_*(\Cone(g_*))$, the homology of the mapping cone of the chain map $g_*:C_*(X)\to C_*(Y)$. We define the relative homotopy groups $\pi_*(Y,X)$ to be $\pi_{*-1}(\hofib(g))$, the shifted homotopy groups of the homotopy fiber $\hofib(g)=\{(p,\gamma)\in X\times Y^I:\gamma(0)=*,\ \gamma(1)=g(p)\}$. These definitions agree naturally with the usual ones.

	Let $f:X\to X$ be a homeomorphism, $X_f$ its mapping torus, and $c_f:X_f\to \BSO_n$ a continuous map. Write $\eta:=c_f^*\gamma^n_{\SO}|_{X\times \{0\}}:E_\eta\to X$ for the resulting vector bundle over $X$ and set $c:=c_f|_{X\times\{0\}}$. We may then view $c_f^*\gamma^n_{\SO}$ as the mapping torus $\eta_{\bar{f}}:(E_\eta)_{\bar{f}}\to X_f$ of a bundle isomorphism $\bar{f}:E_\eta\to E_\eta$ covering $f$. The map $c_f$ induces an automorphism $c^a_f:\hofib(c)\to \hofib(c)$ that sends $(x,\gamma)$ to $(f(x),\gamma*c_f R(x,-))$, where $R:X\times I\to X_f$ sends $(x,t)$ to $[(f(x),1-t)]$.

	Let $\pi:\Fr(\eta)\to X$ be the frame bundle of $\eta$. The tautological framing of $\pi^*\eta$ induces a homotopy $\hat{G}_c:\Fr(\eta)\times I\to \BSO_n$ from the constant map $\Fr(\eta)\to *\to \BSO_n$ to $c\circ \pi$. Equivalently, it defines a map \[G_c:=(\pi(-),\hat{G}_c|_{(-)\times I}):\Fr(\eta)\to \hofib(c).\] Comparing homotopy groups shows that this map is a weak homotopy equivalence.

	\begin{lemma}\label{Gc}
		Under these hypotheses, the following diagram commutes up to homotopy.
		\[\xymatrix{\Fr(\eta)\ar[d]^{\bar{f}}\ar[r]^{G_c}& \hofib(c)\ar[d]^{c^a_f}\\\Fr(\eta)\ar[r]^{G_c}& \hofib(c)}\]
	\end{lemma}
	\begin{proof}
		By definition,
		\[c^a_f\circ G_c(x)=(f\pi(x),\hat{G}_c|_{x\times I}*c_fR(\pi(x),-) )\]
		\[G_c\circ \bar{f}(x)=(\pi\bar{f}(x),\hat{G}_c|_{\bar{f}(x)\times I})\]
		We proceed as in the construction of $\hat{G}_c$. Let $\pi_f:\Fr(\eta_{\bar{f}})\to X_f$ be the frame bundle of $\eta_{\bar{f}}$. The tautological framing induces a homotopy $\hat{G}_{f,c}:\Fr(\eta_{\bar{f}})\times I\to \BSO_n$ from the constant map to $c_f\circ \pi_f$ extending $\hat{G}_c$. The required homotopy $\Fr(\eta)\times I\to \hofib(c)$ is given by
		\[(x,t)\mapsto (f\pi(x),\hat{G}_{f,c}|_{[(\bar{f}(x),1-t)]\times I}*c_fR(\pi(x),-)|_{ [t,1]})\]
	\end{proof}

	Returning to $M$ and $f\in \Torelli(M)$, we obtain the following diagram from the preceding construction.
	\[\xymatrix{\pi_3(\nFr(\SK_2))\ar[d]\ar[r]^{G_{g_M|_{\SK_2}}}_=&\pi_4(\BSO,\SK_2)\ar[d]&\ar[l]^=_q\pi_4(B_2,\SK_2)\ar[d]\ar[r]^=&H_4(B_2,\SK_2)\ar[d]&\ar[l]_=\ar[ld]H_4(B_2)\\\pi_3(\nFr(M))\ar[r]^{G_{g_M}}_=&\pi_4(\BSO,M)&\ar[l]^=_q\pi_4(B_2,M)\ar[r]^=&H_4(B_2,M)& }.\] Combining this diagram with $\pi_3(\nFr(M),\nFr(\SK_2))=\pi_3(M,\SK_2)=H_3$ gives the identifications
	\[\xymatrix{H_4\ar[r]^{g_*}&H_4(B_2)\ar[r]\ar[d]^=&H_4(B_2,M)\ar[r]\ar[d]^=&H_3\ar[r]\ar[d]&0\ar[d]^=\\&\pi_3(\nFr(\SK_2))\ar[r]&\pi_3(\nFr(M))\ar[r]&H_3\ar[r]&0}.\] In particular, $\ker\{\pi_3(\nFr(M))\to H_3\}=H_4(B_2)/g_*H_4$. Under these identifications we obtain the following result.

	\begin{prop}
		Let $f\in \Torelli(M)$ and let $g_f:M_f\to B_2$ be a compatible normal smoothing. Then the following diagram commutes.
		\[\xymatrix{H_3\ar[d]^=\ar[r]^{df^\perp_*-\id\quad }&\ker\{\pi_3(\nFr(M))\to H_3\}\ar[d]^=\\H_3\ar[r]^{\Var(f,g_f)}&H_4(B_2)/g_*H_4}\]
	\end{prop}
	\begin{proof}
		As above, $g_f$ defines an automorphism $g^a_f:\hofib(g)\to \hofib(g)$ sending $(x,\gamma)$ to $(f(x),\gamma*g_fR(x,-))$. The map $g^a_f$ agrees with $g^a_{M_f}$ under the identification of $\pi_4(B_2,M)$ with $\pi_4(\BSO,M)$. By Lemma~\ref{Gc}, it suffices to verify that the following diagram commutes,
		\[\xymatrix{\pi_4(B_2,M)\ar[r]^{g^a_{f*}-\id}\ar[d]^{h\circ\partial}&\pi_4(B_2,M)\ar[d]^h\\H_3\ar[r]^{\Var(f,g_f)}&H_4(B_2,M)}\] where $h$ is the Hurewicz map.

		By definition, each element of $\pi_4(B_2,M)$ is represented by a pair $(\sigma_1,\sigma_2)$ of maps $\sigma_1:\partial\Delta_4\to M$ and $\sigma_2:\Delta_4\to B_2$ satisfying $g\circ \sigma_1=\sigma_2|_{\partial\Delta_4}$. Let $\Delta\in C_4(\Delta_4)$ denote the identity simplex. The Hurewicz map $h:\pi_4(B_2,M)\to H_4(B_2,M)$ sends $[(\sigma_1,\sigma_2)]$ to the class of the cycle $(\sigma_{1*}\partial\Delta,\sigma_{2*}\Delta)\in C_3(M)\oplus C_4(B_2)=\Cone(g_*)_4$. Let $q_f:M\times I\to M_f$ be the quotient map and $P:C_3(M)\to C_4(M\times I)$ the prism operator. Then $h\circ(g^a_{f*}-\id)[(\sigma_1,\sigma_2)]$ is represented by the cycle \[((f_*\circ\sigma_{1*}-\sigma_{1*})\partial\Delta,g_{f_*}\circ q_{f*}P\sigma_{1*}\partial\Delta).\] Its homology class is precisely \[\Var(f,g_f)[\sigma_{1*}\partial\Delta]=\Var(f,g_f)h\partial[(\sigma_1,\sigma_2)].\]
	\end{proof}
	We have thus constructed a homomorphism \[\Var(-):\Torelli(M)\to \Hom(H_3,S_M)\] with kernel $\KernM(M)$.

	\subsection{Exactness of the variation sequence}

	Let $c\in H^2$ be a lift of $w_2$. Using the identifications $H_4(B_2)=\pi_3(\nFr(\SK_2))$ and $H^4(B_2)=\Sym^2H^2\oplus\z\{\frac{p_1-c^2}{2}\}$, we can express the pairing $H_4(B_2)\otimes H^4(B_2)\to \z$ as
	\[ \pi_3(\nFr(\SK_2))\otimes (\Sym^2H^2\oplus\z\{\frac{p_1-c^2}{2}\})\to \z \]
	by the following construction.\label{gh}
	\begin{enumerate}
		\item Under the identification $H^2=H^2(\SK_2)$, the generalized Hopf invariant gives a pairing
		\[ \Hopf:\pi_3(\SK_2)\otimes \Sym^2H^2\to \z \]
		which is perfect. For $\gamma\in \pi_3(\SK_2)$ and $\phi\in \Sym^2H^2$, let $[C\gamma]\in H_4(\SK_2\cup_\gamma D^4)$ be the generator determined by the cone on $\gamma$. Regard $\phi$ as an element of $\Sym^2H^2(\SK_2\cup_\gamma D^4)$ and set $\Hopf(\gamma\otimes \phi):=\langle\cup \phi, [C\gamma]\rangle$.
		\item Let $L_c$ be the complex line bundle over $M$ with $c_1(L_c)=c$, and write $\nu_M$ for the stable normal bundle of $M$, with $\nu_{\SK_2}=\nu_M|_{\SK_2}$. Since $\SK_2$ has the homotopy type of a $2$-dimensional CW complex, the unique spin structure on $\nu_M-L_c$ induces a trivialization $\hat{T}_c:\Fr(\nu_M-L_c)\to \SO$. This gives a map $T_c:\nFr(\SK_2)\to \SO/\SO(2)$ and hence a homomorphism
		\[ T_{c*}:\pi_3(\nFr(\SK_2))\to \pi_3(\SO/\SO(2))=\pi_3(\mathrm{O})\cong \z. \]
	\end{enumerate}
	\begin{rmk}
		For $n\geq 5$, we choose the generator $u'\in\pi_3(\mathrm{O}(n))=\pi_3(\mathrm{O})=\pi_4(B\mathrm{O})$ with Pontryagin number $\langle p_1u',[S^4]\rangle=2$.
	\end{rmk}

	Recall the decomposition $M=M_0\#r(S^3\times S^3)$ with $b_3(M_0)=0$. We may assume that $\SK_2\subset M_0$. Choose an arc in $M$ joining $\SK_2$ to $r(S^3\times S^3)-D^6$ to obtain the submanifold $\SK_3=\SK_2\#_\partial (r(S^3\times S^3)-D^6)\subset M$. Let $\Torelli(\SK_3,\partial)$ denote the group of isotopy classes of Torelli diffeomorphisms of $\SK_3$ relative to the boundary. Since $H_2(M-\SK_3)=H_2$, extension by the identity gives elements of $\Torelli(M)$.

	As for $M$, given $f\in \Torelli(\SK_3,\partial)$, we may assume that $f$ fixes a neighborhood of $d(\xi_i)(S^2)$ pointwise. This gives $\Var'(f):=df_*^\perp-\id\in \Hom(H_3,\pi_3(\nFr(\SK_2)))=\Hom(H_3,H_4(B_2))$. Let $\ExtId:\Torelli(\SK_3,\partial)\to \Torelli(M)$ denote extension by the identity. Then the following diagram commutes.
	\widediag{\xymatrix{\Torelli(\SK_3,\partial)\ar[r]^{\Var'}\ar[d]^{\ExtId}&\Hom(H_3,H_4(B_2))\ar[d]^{(-/H_4)_*}\\\Torelli(M)\ar[r]^{\Var}&\Hom(H_3,\bar S_M)}}\label{Sk-S_M}

	It therefore suffices to construct elements of $\Torelli(\SK_3,\partial)$ whose images generate $\Hom(H_3,\ker\{T_{c*}\otimes \z_2:\pi_3(\nFr(\SK_2))\to\z_2\})$.

	\begin{defn}[Dehn twist]\label{dehntwist}
		Let $S:S^m\times D^{n}\to N^{n+m}$ be an embedding and let $\alpha\in \pi_{n}(\mathrm{O}(m+1))$. Define $\Tw(S,\alpha)\in \m(N,\partial)$ by
		\[ \Tw(S,\alpha)(p)=\begin{cases}
			S(\alpha(y)x,y) &p=S(x,y)\\
			p &p\notin \im S
		\end{cases} \]
	\end{defn}

	\begin{lemma}\label{DehnH}
		Suppose that $n=m>1$ and that the Euler number of $\alpha$ is $k$. Then
		\[\Tw(S,\alpha)_*:H_n(N)\to H_n(N),\ x\mapsto x+kQ_N([S],x)[S]\]
		where $Q_N(-,-)$ denotes the intersection form of $N$.
	\end{lemma}
	\begin{proof}
		Choose a basepoint $p\in S^n$ and set $N_S=N-S(S^n\times\mathring{D}^n)$ and $\bar{N}=N_S\cup S(\{p\}\times D^n)\subset N$. Since $\bar{N}$ is obtained from $N$ by removing an open disk, the inclusion $i_N:\bar{N}\to N$ induces $H_n(\bar{N})=H_n(N)$. Identify $\bar{N}\vee S^n$ with $\bar{N}/S(\{p\}\times \frac{1}{2}S^{n-1})$, and let $q_N:\bar{N}\to \bar{N}\vee S^n$ be the quotient map. We then have the commutative diagram
		\[\xymatrix{H_n(\bar{N})\ar[d]^=\ar[rr]^{q_{N*}}&&H_n(\bar{N}\vee S^n)\ar[d]^=\\H_n(N)\ar[rr]^{(\id,Q_N(-,[S]))}&& H_n(N)\oplus\z}\]
		The lemma now follows from the homotopy commutativity of the diagram
		\[\xymatrix{\bar{N}\ar[r]^{q_{N*}}\ar[dr]_{\Tw(S,\alpha)\circ i_N}& \bar{N}\vee S^n\ar[d]^{i_N\vee S_{\mathrm{cor}}\circ \operatorname{ev}_p(\alpha)}\\ &N}\]
		where $\operatorname{ev}_p(\alpha):S^n\to S^n$ evaluates $\alpha$ at $p$ and $S_{\mathrm{cor}}:S^n\to N$ is the restriction of $S$ to $S^n\times \{0\}$.
	\end{proof}

	Let $S_j=D^3_{j+}\cup_\partial D^3_{j-}$ be copies of $S^3$. Form $P$ as the boundary connected sum of $S_0\times D^3$ and the plumbing $\operatorname{pl}(S_1\times D^3,S_2\times D^3)$ along disks in $\partial S_0\times D^3$ and $\partial S_1\times D^3$, respectively,
	\[ P=S_0\times D^3\#_\partial(S_1\times D^3\sqcup S_2\times D^3/(x,y)_{1-}\simeq (y,x)_{2+}) \]
	Identify $S^3$ with $\sympl(1)$. Let $\tau_s$ denote the left-invariant framing of $S^3$, $\tau_d$ the standard framing of $D^3$, and $\Fr(P)$ the tangent frame bundle of $P$. There is a framing $\tau_P:P\to \Fr(P)$ extending $(\tau_s,\tau_d)_0$, $(\tau_s,\tau_d)_1$, and $(\tau_d,\tau_s)_2$. It induces an isomorphism $\Fr(P)=\mathrm{O}(6)\times P$.

	We also use $S_j\times D^3$ and $S_j$ for the embeddings $S^3\times D^3 \to P$ and $S^3\to P$, respectively, given by the construction of $P$. Set $e:=[\tau_P\circ S_1],f:=[\tau_P\circ S_2],z=[\tau_P\circ S_0]\in \pi_3(\Fr(P))$ and let $u\in \pi_3(\Fr(P))$ be the image of $u'\in\pi_3(\mathrm{O}(6))$ under the fiber inclusion. Write $\pi_P:\Fr(P)\to P$ for the projection and set $(e',f',z'):=\pi_{P*}(e,f,z)\in \pi_3(P)$. Then $\{e,f,z,u\}$ is a basis of $\pi_3(\Fr(P))$, $\{e',f',z'\}$ is a basis of $\pi_3(P)$, and $\pi_{P*}u=0$.

	\begin{lemma}\label{DeP}
		Let $\alpha\in \pi_3(\mathrm{O}(4))$ represent a vector bundle with Euler number $k$ and Pontryagin number $2l$. Let $S_D:S^3\times D^3\to P$ be an embedding such that $S_{D*}[S^3]=e'+z'$. Then
		\begin{gather*}
			d\,\Tw(S_1\times D^3,\alpha)_*(e,z,u)=(e,z,u)=d\,\Tw(S_D,\alpha)_*(e,z,u)\\
			\Tw(S_1\times D^3,\alpha)_*f'=f'+ke',\ \Tw(S_D,\alpha)_* f'=f'+ke'+kz'
		\end{gather*}
		Moreover, if $k=0$, then $d\,\Tw(S_1\times D^3,\alpha)_* f=f+lu$.
	\end{lemma}
	\begin{proof}
		By Whitney's theorem, we may isotope $S_1\times D$ and $S_D$ so that their images are disjoint from $S_0\times D$ and $S_1\times D$. The corresponding Dehn twists therefore fix $(e,z,u)$. Since $H_3(P)=\pi_3(P)$, Lemma~\ref{DehnH} gives the action of these twists on $f'$.

		Suppose now that $k=0$. Then $\alpha\in \im(i_*:\pi_3(\SO(3))\to\pi_3(\SO(4)))$. Choose a preimage $\hat{\alpha}\in \pi_3(\SO(3))$ of $\alpha$. It suffices to prove that $d\,\Tw(S_1\times D^3,i_*\hat{\alpha})_* f=f+lu$. Indeed, $\Tw(S_1\times D^3,i_*\hat{\alpha})$ fixes $D^3_{2+}\times \{0\}\cup D^3_{2-}\times D^3$ and twists the normal framing of $D^3_{2+}\times \{0\}$ by $\hat{\alpha}:D^3\to \SO(3)$, which has Pontryagin number $2l$.

	\end{proof}
	\begin{rmk}
		By \cite{Mi56}, the Euler and Pontryagin numbers define an isomorphism $(eu,p_1):\pi_3(\mathrm{O}(4))\to \operatorname{span}_\z\{(1,2),(1,-2)\}$.
	\end{rmk}

	For a trivial bundle, $df^\perp$ is determined by $df$. The preceding lemma therefore also describes $d\,\Tw(S,\alpha)^\perp_*$.

	Let $\{e_i,f_i:S^3\times D^3\to \SK_3\}^{\frac{b_3}{2}}_{i=1}$ be the embeddings arising from the $\frac{b_3}{2}S^3\times S^3$ summands in the decomposition $\SK_3=\SK_2\#_\partial(\frac{b_3}{2}S^3\times S^3-D^6)$, and fix $x\in \pi_3(\SK_2)\subset \pi_3(\SK_3)$. For each $1\leq i\leq\frac{b_3}{2}$, the construction of $P$ gives an embedding $e_P^{i,x}:P\to \SK_3$ (respectively, $f_P^{i,x}$) that sends the isotopy class of $(S_1\times D^3,S_2\times D^3)$ to that of $(e_i,f_i)$ (respectively, $(f_i,-e_i)$) and the homotopy class $[S_0]$ to $x$. By Whitney's theorem, we may assume that $e_P^{i,x}(P)$ is disjoint from a neighborhood of $d(\xi_i)(S^2)$, $e_j(S^3)$, and $f_j(S^3)$ for every $j\neq i$.

	\begin{lemma}\label{sur-pV}
		Let $\pi_{\SK}:\nFr(\SK_2)\to \SK_2$ be the projection. Then the homomorphism
		\[ \pi_{\SK*}\circ \Var':\Torelli(\SK_3,\partial)\to \Hom(H_3,\pi_3(\SK_2)) \]
		is surjective.
	\end{lemma}
	\begin{proof}
		Let $\alpha\in \pi_3(\mathrm{O}(4))$ represent a vector bundle with Euler number $-1$. Choose an embedding $S_D:S^3\times D^3\to P$ such that $S_{D*}[S^3]=e'+z'$ and set
		\[ g_P:=\Tw(S_1\times D^3,\alpha)\circ \Tw(S_D,-\alpha)\in \m(P,\partial) \]
		By Lemma~\ref{DeP}, $g_{P*}(e',f',z')=(e',f'+z',z')$.

		Extending $g_P$ to $\SK_3$ by the identity along $e_P^{i,x}$ gives $g^{e,i,x}_{P}\in \m(\SK_3,\partial)$. Then $g^{e,i,x}_{P}\in \Torelli(\SK_3,\partial)$, and $\Var'g^{e,i,x}_{P}$ sends $[e_j],[f_j]$ to $0$ for every $j\neq i$. By the construction of $g_P$, the map $\pi_{\SK*}\circ \Var'g^{e,i,x}_{P}$ sends $([e_i],[f_i])$ to $(0,x)$. Thus $\pi_{\SK*}\Var'g^{e,i,x}_{P}=x[f_i]^\vee $, where $\{[e_i]^\vee,[f_i]^\vee\}^{\frac{b_3}{2}}_{i=1}\subset H^3$ is the basis dual to $\{[e_i],[f_i]\}^{\frac{b_3}{2}}_{i=1}\subset H_3$. Similarly, we construct $g^{f,i,x}_{P}$ using $f_P^{i,x}$ so that $\pi_{\SK*}\Var'g^{f,i,x}_{P}=x[e_i]^\vee$. This proves surjectivity.
	\end{proof}

	\begin{lemma}\label{sur-TV}
		For the homomorphisms $T_{c*}\otimes\z_2:\pi_3(\nFr(\SK_2))\to \z_2$ and $\pi_{\SK*}:\pi_3(\nFr(\SK_2))\to \pi_3(\SK_2)$ constructed above, the subgroup
		\[ \Hom(H_3,\ker(T_{c*}\otimes\z_2)\cap \ker(\pi_{\SK*})) \]
		is contained in the image of $\Var'$.
	\end{lemma}
	\begin{proof}
		Let $\hat{u}\in \pi_3(\nFr(\SK_2))\subset \pi_3(\nFr(\SK_3))$ be the image of $u'\in\pi_3(\mathrm{O}(6))=\pi_3(\mathrm{O})$ under the fiber inclusion. Then $\pi_{\SK*}\hat{u}=0$ and $T_{c*}\hat{u}=1$. The pairing $(\Hopf,T_{c*}):\pi_3(\nFr(\SK_2))\oplus H^4(B_2)\to\z$ agrees with the usual pairing $H_4(B_2)\oplus H^4(B_2)\to\z$ under the identification $\pi_3(\nFr(\SK_2))=H_4(B_2)$. Hence $2\hat{u}$ freely generates $\ker(T_{c*}\otimes\z_2)\cap \ker(\pi_{\SK*})$.

		Choose $\alpha\in \pi_3(\mathrm{O}(4))$ representing a vector bundle with Euler number $0$ and Pontryagin number $4$. As in Lemma~\ref{sur-pV}, extend $\Tw(S_1\times D^3,\alpha)$ to $\SK_3$ by the identity along $e_P^{i,0}$ and $f_P^{i,0}$. The images of the resulting diffeomorphisms generate $\Hom(H_3,\ker(T_{c*}\otimes\z_2)\cap \ker(\pi_{\SK*}))$.
	\end{proof}

	The diagram in Section~\ref{Sk-S_M} and Lemmas~\ref{sur-pV} and~\ref{sur-TV} show that $\im \Var$ contains a subgroup of $\Hom(H_3,\bar S_M)$ of index $2^{b_3}$. This is precisely the index $[\Hom(H_3,\bar S_M):\Hom(H_3,S_M)]$. We conclude that the following proposition holds.

	\begin{prop}\label{sur-var}
		$\Var:\Torelli(M)\to \Hom(H_3,S_M)$ is surjective.
	\end{prop}

	\section{The Kreck--Stolz invariant}\label{K-S inv}
	\subsection{The group of good normal smoothings}

	Set $B:=B_2\times K(H_4,4)$ and $q_B=q\circ \pr_1:B\to \BSO$. Let $\iota_4:M\to K(H_4,4)$ be the homotopy class satisfying $\iota_{4*}=\id_{H_4}$. Then $g_B:=(g,\iota_4):M\to B$ is a normal $2$-smoothing of $M$ in $(B,q_B)$. Proposition~\ref{HB2} and the K\"unneth formula determine the low-dimensional homology groups. In particular, $H_i(B)=H_i(B_2)$ for $i\leq 3$, and $H_4(B)=H_4(B_2)\oplus H_4$.

	\begin{prop}\label{MCGD}
		Let $N^n$ be a closed, simply connected manifold.
		\begin{enumerate}
			\item The forgetful map fits into an exact sequence \cite{Wa63}
			\[ \z_2\to \m(N,D)\to \m(N)\to \{\pm 1\}^\times. \]
			\item If $N$ is nonspin or admits an $S^1$-action with a fixed point $p$ at which the isotropy representation represents a nontrivial element of $\pi_1(\GL(T_pN))$, then the image of the leftmost group $\z_2$ is $\{0\}$.
		\end{enumerate}
	\end{prop}
	\begin{proof}
		Up to weak homotopy equivalence, evaluation on a frame gives a fibration
		\[ \Diff(N,D)\to \Diff(N)\to \Fr(N). \]
		The result follows from the associated long exact sequence of homotopy groups. Indeed, if $N$ is nonspin, the fibration $\Fr(N)\to N\to \BSO_n$ implies that $\pi_1(\Fr(N))$ is trivial. If $N$ admits an $S^1$-action with a fixed point $p$ at which the isotropy representation represents a nontrivial element of $\pi_1(\GL(T_pN))\cong\z_2$, then $\pi_1(\Diff(N))\to \pi_1(\Fr(N))=\pi_1(\Fr(T_pN))$ is surjective.
	\end{proof}

	Let $\mathrm{sp}:S^1\times D^6\to \BSpin$ be the normal smoothing in $(\BSpin,\gamma_{\Spin})$ induced by $S^1\times D^6=\partial(D^2\times D^6)$. Composing $\mathrm{sp}$ with the map to $B_2$ given by $f_{\Spin}:\BSpin\to B_2$ yields a normal smoothing $\hat{\mathrm{sp}}:S^1\times D^6\to B_2$ in $(B_2,q)$. By obstruction theory, every $f\in \Torelli(M,D)$ admits a unique compatible normal smoothing $g_{f,D}:M_f\to B_2$ whose restriction to $S^1\times D$ agrees with $\hat{\mathrm{sp}}$.

	\begin{defn}
		A pair $(f,g^B_f)$, where $f\in \KernM(M,D)$ and $g^B_f:M_f\to B$ is a normal smoothing of $M_f$ in $(B,q_B)$, is called a good normal smoothing if the following conditions hold.
		\begin{enumerate}
			\item $\pr_1\circ g^B_f=g_{f,D}$
			\item $g^B_f|_{M\times\{0\}}=g_B$
			\item $\im\{g^B_{f*}:H_4(M_f)\to H_4(B)\}=\im\{g_{B*}:H_4\to H_4(B)\}$
		\end{enumerate}
		Two good normal smoothings $(f_1,g^B_1)$ and $(f_2,g^B_2)$ are equivalent if there is a bundle isomorphism $G^B:M_{f_1}\to M_{f_2}$ fixing $M\times\{0\}\cup S^1\times D$ pointwise and satisfying $g^B_1 =g^B_2\circ G^B$. Let $\KernM^{\mathrm{g}}(M,D)$ be the set of equivalence classes of good normal smoothings.
	\end{defn}

	We equip $\KernM^{\mathrm{g}}(M,D)$ with a group structure for which the forgetful map is a homomorphism. Set
	\begin{gather*}
		D_0:=\{z\in \mathbb{C}:|z|\leq 4,|z-2|\geq 1,|z+2|\geq 1\},\\
		D_{0+}= D_{0}\cap \{z:\operatorname{Im}z\geq 0\},\ D_{0-}= D_{0}\cap \{z:\operatorname{Im}z\leq 0\},\\
		S^1_1:=\{z:|z+2|=1\},\ S^1_2:=\{z:|z-2|=1\},\ S^1_3:=\{z:|z|=4\}
	\end{gather*}
	For $f_1,f_2\in \KernM(M,D)$, define $M(f_1,f_2)$ by the pushout
	\widediag{\xymatrix{M\times{[-4,-3]\sqcup[-1,1]\sqcup[3,4]}\ar[r]^{\ \ \ \ \ \ \ \ \ \ i}\ar[d]_{i\circ (f^{-1}_1\times \id_{[-4,-3]}\sqcup \id\times \id_{[-1,1]}\sqcup f_2\times \id_{[3,4]})}&M\times D_{0+}\ar[d]\\
			M\times D_{0-}\ar[r]&M(f_1,f_2)}}

	Thus $M(f_1,f_2)$ is a smooth fiber bundle over $D_0$ with fiber $M$. The natural inclusions identify $M\times D_{0\pm}$ and $D\times D_0$ with subspaces of $M(f_1,f_2)$. We identify $M_{f_1}$, $M_{f_2}$, and $M_{f_1\circ f_2}$ with the restrictions $M(f_1,f_2)|_{S^1_1}$, $M(f_1,f_2)|_{S^1_2}$, and $M(f_1,f_2)|_{S^1_3}$, respectively, by the following maps.
	\[ M_{f_1}\to M(f_1,f_2),\ [p,t]\mapsto \begin{cases}
		(p,e^{2\pi it}-2)\in M\times D_{0+}&t\leq \frac{1}{2}\\
		(f_1^{-1}(p),e^{2\pi it}-2)\in M\times D_{0-}&t\geq \frac{1}{2}
	\end{cases} \]
	\[ M_{f_2}\to M(f_1,f_2),\ [p,t]\mapsto \begin{cases}
		(p,e^{2\pi it}+2)\in M\times D_{0+}&t\leq \frac{1}{2}\\
		(p,e^{2\pi it}+2)\in M\times D_{0-}&t\geq \frac{1}{2}
	\end{cases} \]
	\[ M_{f_1\circ f_2}\to M(f_1,f_2),\ [p,t]\mapsto \begin{cases}
		(p,4e^{2\pi it})\in M\times D_{0+}&t\leq \frac{1}{2}\\
		(f_1^{-1}(p),4e^{2\pi it})\in M\times D_{0-}&t\geq \frac{1}{2}
	\end{cases} \]
	Let $\mathrm{sp}_2:D_0\times D^6\to \BSpin$ denote the normal smoothing in $(\BSpin,\gamma_{\Spin})$ induced by $D_0\subset\mathbb{C}$. Composing $\mathrm{sp}_2$ with the map to $B_2$ given by $f_{\Spin}:\BSpin\to B_2$ yields a normal smoothing $\hat{\mathrm{sp}}_2:D_0\times D\to B_2$. Fix $[f_1,g^B_1],[f_2,g^B_2]\in \KernM^{\mathrm{g}}(M,D)$. Since $M_{f_1}\cup M_{f_2}\cup M\times D_{0+}\cup D\times D_0$ is a deformation retract of $M(f_1,f_2)$, the map $g^B_1\cup g^B_2\cup g_B\circ \pr_1\cup\hat{\mathrm{sp}}_2$ extends uniquely to a normal smoothing $g^B_{f_1,f_2}$ of $M(f_1,f_2)$ in $(B,q_B)$. Let $g^B_{f_1\circ f_2}$ be the restriction of $g^B_{f_1,f_2}$ to $M_{f_1\circ f_2}$. Then $(f_1\circ f_2,g^B_{f_1\circ f_2})$ is a good normal smoothing. We define the product $\circ$ on $\KernM^{\mathrm{g}}(M,D)$ by
	\[ [f_1,g^B_1]\circ[f_2,g^B_2]:=[f_1\circ f_2,g^B_{f_1\circ f_2}]. \]
	The definitions show that this product makes $\KernM^{\mathrm{g}}(M,D)$ a group with identity $[\id,g_B\circ \pr_1]$.

	Since $\pr_2:B\to K(H_4,4)$ induces a splitting of $g_{B*}:H_4\to H_4(B)$, we have a split exact sequence
	\widediag{\xymatrix{&&H_4(B_2)\ar[d]^{(\id,\ast)_*}\ar[rd]^=&&\\0\ar[r]&H_4\ar[r]^{g_{B*}}&H_4(B)\ar[r]^{\mathrm{quot}}&\coker(g_{B*})\ar[r]&0.}}
	This determines an element
	\[ \ell_M\in \Hom(H_4(B),H_4(B_2))=H^4(B;H_4(B_2))=[B,K(H_4(B_2),4)]. \]
	Under the K\"unneth identification $H_4(B)=H_4(B_2)\oplus H_4$, the map $\ell_M$ takes the form \[\langle \id,-g_*\rangle: H_4(B_2)\oplus H_4\to H_4(B_2).\]\label{lm}

	The map $f_{\Spin}:\BSpin\to B_2$ induces a homomorphism $\Omega^{\Spin}_8\to\Omega_8(B,q_B)$. Since $\Sign(\mathbb{H}P^2)=1$, the signature homomorphism $\Sign:\Omega_8(B,q_B)\to\z$ is surjective. Moreover, $\Omega_7(B,q_B)=0$ by \cite{Kre18}. Thus $g^B_f:M_f\to B$ admits a coboundary $G^B_f:W\to B$ with $\Sign(W)=0$ for every $[f,g^B_f]\in \KernM^{\mathrm{g}}(M,D)$. We also have $\ell_M\circ g^B_f\simeq \ast$ because $(f,g^B_f)$ is a good normal smoothing. This gives the commutative diagram
	\widediag{\xymatrix{M_f\ar[r]^{i_{\mathrm{cone}}}\ar[d]^{\partial W}&\Cone(M_f)\ar[d]^{\ell_M\circ g^B_f\simeq \ast}\\W\ar[r]^{\ell_M\circ G^B_f}&K(H_4(B_2),4)}}
	By the collar neighborhood theorem, this diagram determines a unique element
	\[ \kappa(W,G^B_f)\in [W/M_f, K(H_4(B_2),4)]/[\Sigma M_f,K(H_4(B_2),4)] \]
	The vanishing of cup products on $\Sigma M_f$ ensures that the following definition is independent of the choices involved.

	\begin{defn}
		Identifying $H_8(K(H_4(B_2),4))_{\free}$ with $\Gamma^2H_4(B_2)$, we define \[\KS:\KernM^{\mathrm{g}}(M,D)\to \Gamma^2H_4(B_2)/\mathcal{L}_M\] by
		\[ \KS(f,g^B_f)=[\kappa(W,G^B_f)_*[W/M_f]] \]
		where $(W,G^B_f)$ is a coboundary of $(M_f,g^B_f)$ with $\Sign(W)=0$ and
		\begin{gather*}
			\mathcal{L}_M:=[\ell_{M*}h_\Omega\Omega_8(B,q_B)_0]\subset H_8(K(H_4(B_2),4))_{\free}=\Gamma^2H_4(B_2)\\
			h_\Omega:\Omega_8(B,q_B)\to H_8(B),\ h_\Omega[N,f]=f_*[N],\\
			\Omega_8(B,q_B)_0:=\{[N,f]\in \Omega_8(B,q_B):\Sign(N)=0\}.
		\end{gather*}
	\end{defn}

	Let $(W_1,G^B_1)$, $(W_2,G^B_2)$, and $(W_3,-G^B_3)$ be coboundaries of the good normal smoothings $(f_1,g^B_{f_1})$, $(f_2,g^B_{f_2})$, and $(f_1\circ f_2,g^B_{f_1\circ f_2})$, respectively, with $\Sign(W_i)=0$. There is a normal smoothing of $W_i\cup_{\partial W_i}M(f_1,f_2)$ extending $G^B_i$, and Wall's formula \cite{Wa69} gives $\Sign(W_i\cup_{\partial W_i}M(f_1,f_2))=0$. Thus $\KS$ is a homomorphism.

	The K\"unneth formula identifies $H_4(M_{\id})=H_4(M\times S^1)$ with $H_4\oplus H_3$. For each $\phi\in \Hom(H_3,\ker\{H_4\to H_4(B_2)\})$, define $g_\phi\in [M_{\id},K(H_4,4)]=\Hom(H_4\oplus H_3,H_4)$ by $g_\phi=\id_{H_4}+\phi$ and set $g^B_\phi=(g_B\circ \pr_1,g_\phi):M_{\id}\to B$. Then $\phi\mapsto [\id,g^B_\phi]$ defines a homomorphism $\Hom(H_3,\ker\{H_4\to H_4(B_2)\})\to \KernM^{\mathrm{g}}(M,D)$. A diagram chase using the definitions gives the following result.

	\begin{lemma}
		The forgetful map $\KernM^{\mathrm{g}}(M,D)\to \KernM(M,D)$ fits into the exact sequence
		\[ \Hom(H_3,\ker\{H_4\to H_4(B_2)\})\to \KernM^{\mathrm{g}}(M,D)\to \KernM(M,D)\to 0 \]
	\end{lemma}

	An explicit coboundary gives the following vanishing result.

	\begin{lemma}
		$\KS(\id,g^B_\phi)=0,\ \forall\phi\in \Hom(H_3,\ker\{H_4\to H_4(B_2)\})$
	\end{lemma}
	\begin{proof}
		Write $M=M_0\#_i^{\frac{b_3}{2}}(S^3\times S^3)_i$ as before. Let $\{e_i,f_j\}^{\frac{b_3}{2}}_{i=1}\subset H_3$ be the corresponding symplectic basis and $\{e^\vee_i,f^\vee_j\}^{\frac{b_3}{2}}_{i=1}\subset H^3$ its dual basis. It suffices to prove $\KS(\id,g^B_{xe^\vee_i})=0=\KS(\id,g^B_{xf^\vee_i})$ for every $i$ and every $x\in \ker\{H_4\to H_4(B_2)\}$.

		Set $M_i=M_0\#_{j\neq i}(S^3\times S^3)_i$. Write $M$ as the connected sum of $M_i$ and $S^3\times S^3$ along $i_{m,i}:D^6\to M_i$ and $i_{ss}:D^6\to S^3\times S^3$, respectively. We may assume that $D\subset M_i-\im i_{m,i}\subset M$. Define $W_{e,i}$ by the pushout
		\widediag{\xymatrix{D^6\times S^1\ar[r]^{(i_{m,i},\id_{S^1})}\ar[d]_{(i_{ss},\id_{S^1})}&M_i\times D^2\ar[d]\\(D^4\times S^3)\times S^1\ar[r]&W_{e,i}}}
		Then $\partial W_{e,i}=M\times S^1$, and the Mayer--Vietoris sequence gives the identifications
		\begin{gather*}
			H_k(W_{e,i})=H_k(M_i)=H_k,\ \forall k\leq 2\\
			H_3(W_{e,i})=H_3(M_i)\oplus\z\{f_i\}=H_3/\{e_i\}\\
			H_4(W_{e,i})=H_4(M_i)\oplus\z\{f_i\times [S^1]\}=H_4\oplus\z
		\end{gather*}
		Under these identifications, the inclusion $M\times S^1\cup D\times D^2\to W_{e,i}$ induces the following maps on homology.
		\begin{gather*}
			\id:H_k\to H_k, \forall k\leq 2\\
			(a,b)\mapsto [a]:H_3\oplus H_2\to H_3/\{e_i\}\\
			(a,b)\mapsto (a,[f_i]^\vee b):H_4\oplus H_3\to H_4\oplus\z
		\end{gather*}
		Thus $(W_{e,i}, M\times S^1\cup D\times D^2)$ is $3$-connected, and the restriction of $g\times \pr_1:M\times D^2\to B_2$ to $M\times S^1\cup D\times D^2$ extends to a normal smoothing $g^W_{e,i}$ of $W_{e,i}$ in $(B_2,q)$. Set $\Phi=\id_{H_4}\oplus x(-)\in \Hom(H_4\oplus\z,H_4)=[W_{e,i},K(H_4,4)]$. Then $(g^W_{e,i},\Phi):W_{e,i}\to B$ is a coboundary of $(\id,g^B_{xf^\vee_i})$. By construction, the intersection form of $W_{e,i}$, given by $H_4(W_{e,i})\otimes H_4(W_{e,i})\to \z$, vanishes. Hence $\Sign(W_{e,i})=0$ and $\KS(\id,g^B_{xf^\vee_i};W_{e,i},(g^W_{e,i},\Phi))=0$. It follows that $\KS(\id,g^B_{xf^\vee_i})=0$. The same argument gives $\KS(\id,g^B_{xe^\vee_i})=0$, completing the proof.
	\end{proof}

	The invariant therefore descends to a homomorphism $\KS:\KernM(M,D)\to \Gamma^2H_4(B_2)/\mathcal{L}_M$.

	The Kronecker pairing relates $\KS$ to the generalized Kreck--Stolz invariant of \cite{Kre18,KreSu}. Fix $(f,g^B_f)\in \KernM^{\mathrm{g}}(M,D)$, a coboundary $(W,G^B_f)$ of $(M_f,g^B_f)$ with $\Sign(W)=0$, and classes $\alpha_1,\alpha_2\in H^4(B_2)$. To compute $\langle\alpha_1\alpha_2, \kappa(W,G^B_f)_*[W/M_f]\rangle$, observe that $\ell_{M*}$ admits a section. Thus $\ell_M^*:H^4(B_2)\to H^4(B)$ maps $H^4(B_2)$ isomorphically onto the kernel of $g^*_B:H^4(B)\to H^4$. This is also the kernel of $g^{B*}_f:H^4(B)\to H^4(M_f)$ because $g^B_f$ is good. Consider the exact sequence \[H^4(W,M_f)\to H^4(W)\to H^4(M_f).\] Since $g^{B*}_f\ell_M^*\alpha_i$ vanishes in $H^4(M_f)$, the class $G^{B*}_f\ell_M^*\alpha_i\in H^4(W)$ has a preimage $\hat{\alpha}_i$ in $H^4(W,M_f)$. The number $\langle\hat{\alpha}_1\hat{\alpha}_2,[W,M_f]\rangle$ is independent of the choice of $\hat{\alpha}_i$. Since $\kappa(W,G^B_f)^*\alpha_i\in H^4(W/M_f)$ is itself a preimage of $\alpha_i$, we obtain \[\langle\hat{\alpha}_1\hat{\alpha}_2,[W,M_f]\rangle=\langle\alpha_1\alpha_2, \kappa(W,G^B_f)_*[W/M_f]\rangle.\]

	\begin{thm}\label{KSinj}
		$\KS:\KernM(M,D)\to \Gamma^2H_4(B_2)/\mathcal{L}_M$ is injective.
	\end{thm}
	\begin{proof}
		For $f\in \KernM(M,D)$, the equality $\KS(f)=0$ implies the hypothesis of \cite[Theorem~5(b)]{Kre18}. If $M$ is nonspin, the result follows from that theorem and Proposition~\ref{MCGD}. If $M$ is spin, then $q_B^*\gamma_{\SO}$ is also spin, and the argument follows that of \cite[Proposition~6.2]{KreSu} or \cite[Proposition~4.2]{Hu26}.
	\end{proof}

	\section{Computation of \texorpdfstring{$\KernM(M,D)$}{K(M,D)}}\label{compK}

	By Theorem~\ref{KSinj}, $\KS:\KernM(M,D)\to \Gamma^2H_4(B_2)/\mathcal{L}_M$ is injective. We now show that its image is the subgroup in Theorem~\ref{Mth}(2).
	As explained in Section~\ref{K-S inv}, we can describe $\KS$ in terms of characteristic numbers, which we introduce below.
	More precisely, for $f,g\in \KernM(M,D)$, we have $\KS(f)=\KS(g)$ if and only if the corresponding characteristic numbers agree modulo those of $\Omega_8(B,q_B)$. We compute $\Omega_8(B,q_B)$ in Section~\ref{Omega8B}.
	In Section~\ref{examples} we specialize to \(b_2=1\) and recover the result of \cite{KreSu}.

	We first establish the congruences in Theorem~\ref{Mth} and then construct Dehn twists realizing all the permitted values of the characteristic numbers.
	This determines $\KernM(M,D)$ because $\KS$ is injective.

	\subsection{Congruences for the Kreck--Stolz invariant}\label{modKS}
	We first prove that the image of $\KS$ lies in the subgroup of Theorem~\ref{Mth}(2).
	\begin{thm}\label{mod8&2}
		Let $[f,g^B_f]\in \KernM^{\mathrm{g}}(M,D)$ and let $(W,G^B_f)$ be a coboundary of $(M_f,g^B_f)$ with $\Sign(W)=0$. Then
		\[\langle(\frac{p_1-c^2}{2})^2, \kappa(W,G^B_f)_*[W/M_f]\rangle\equiv 0\pmod 8,\]\[\langle\frac{p_1-c^2}{2}s-s^2, \kappa(W,G^B_f)_*[W/M_f]\rangle\equiv 0\pmod 2\]
		for every $s\in \Sym^2H^2$ and every $c\in H^2$ lifting $w_2$.
	\end{thm}
	\begin{proof}
		We first claim that
		\[G^{B*}_f\ell_M^*\frac{p_1-c^2}{2}\equiv v_4(W)\in H^4(W;\z_2).\]
		A consequence of \cite[Lemma~5.2]{milnor1973symmetric} then gives $0=\Sign(W)=\langle (G^{B*}_f\ell_M^*\frac{p_1-c^2}{2})^2, [W,\partial W]\rangle \pmod 8$.
		We include the elementary but lengthy argument in the appendix, as we could find no reference for it.

		It remains to prove the claim.
		Identify $H^4(B)$ with $H^4(B_2)\oplus H^4$. Since $G^B_f$ covers the normal Gauss map of $W$, we have \[G^{B*}_f(\frac{p_1-c^2}{2},0)=\frac{-p_1(W)-G^{B*}_fc^2}{2}\equiv v_4(W)\ \pmod 2.\] By the construction of $\ell_M$, we have \[\ell_M^*\frac{p_1-c^2}{2}=(\frac{p_1-c^2}{2},\frac{p_1(M)+c^2}{2})\in H^4(B_2)\oplus H^4.\] The claim now follows from $\frac{p_1(M)+c^2}{2}\equiv v_4(M)=0\ \pmod 2$.
	\end{proof}

	\subsection{Dehn twists}\label{dehn}
	We prove Theorem~\ref{Mth}(2) here and part~(3) in the next subsection. Throughout both subsections, set $b_2=b_2(M)$. Choose bases $\{x_i\}_{i=1}^{b_2}$ and $\{y_i\}_{i=1}^{b_2}$ of $H^2$ and $H^4$, respectively, dual under the cup product, so that $\langle x_iy_j,[M]\rangle=\delta_{ij}$. Fix a lift $c\in H^2$ of $w_2(M)$, taking $c=0$ if $M$ is spin and, without loss of generality, $c=x_1$ if $M$ is nonspin. Set
	\[ \bar{p}:=\frac{-p_1+c^2}{2}\in H^4(B_2)\subset H^4(B_2)\oplus H^4= H^4(B), \]
	an integral lift of $v_4\in H^4(B)$. Then $2g^*_B\bar{p}=p_1(TM)+g^*_Bc^2$. This notation is convenient because most of our characteristic numbers involve the first Pontryagin class of the tangent bundle. The classes $\{x_i\}_{i=1}^{b_2}$, $\{y_i\}_{i=1}^{b_2}$, and $\bar{p}$ determine a basis of \[H^4(B)=\Sym^2H^2\oplus \z \{\bar{p}\}\oplus H^4.\]
	On $M$, write
	\[ x_ix_j=\sum_k a^k_{ij}y_k,\qquad \bar{p}=\sum_k b^ky_k. \]
	The integers $b^k$ are even, since $v_4(M)=0$.

	Let $[f,g^B_f]\in \KernM^{\mathrm{g}}(M,D)$ and let $(W,G^B_f)$ be a coboundary of $(M_f,g^B_f)$ with $\Sign(W)=0$. By definition, $\ker(g_f^{B*}:H^4(B)\to H^4(M_f))$ is generated by $x_ix_j-a_{ij}^ky_k$ and $\bar{p}-b^ky_k$.

	Pulling these classes back to $H^4(W)$ along $G_f^B$ gives
	\[ \alpha_{ij}:=G^{B*}_f\ell_M^*(x_ix_j)=G^{B*}_f\Big(x_ix_j-\sum_k a^k_{ij}y_k\Big),\qquad \beta:=G^{B*}_f\ell_M^*(\bar{p})=G^{B*}_f\Big(\bar{p}-\sum_k b^ky_k\Big) \]

	Since $\alpha_{ij}|_{\partial W}$ and $\beta|_{\partial W}$ are both $0$, choose lifts $\hat{\alpha}_{ij}, \hat{\beta}$ in $H^4(W,\partial W).$ Write $\beta\alpha_{ij}(W)$ for $\langle \hat{\alpha}_{ij} \hat{\beta},[W,\partial W]\rangle$ and define $\beta^2(W)$ and $\alpha_{ij}\alpha_{kl}(W)$ similarly. By the discussion preceding Theorem~\ref{KSinj}, these characteristic numbers determine $\kappa(W,G^B_f)$.

	Theorem~\ref{mod8&2} implies that the numbers
	\[ \frac{\beta^2(W)}{8},\qquad \frac{\beta\alpha_{ij}+\alpha_{ij}^2}{2}(W),\qquad \alpha_{ij}\alpha_{kl}(W)\]
	are integers for $i\leq j$, $k\leq l$, and $(i,j)\leq(k,l)$ in lexicographic order.

	\begin{thm}\label{Mth22}
		Each of the following sets of values is realized by some $[f,g^B_f]\in \KernM^{\mathrm{g}}(M,D)$ and a coboundary $(W,G^B_f)$ of $(M_f,g^B_f)$ with $\Sign(W)=0$.
		\begin{enumerate}
			\item $\beta^2(W)=8$, with all other characteristic numbers equal to $0$.
			\item $(\beta\alpha_{ij}+\alpha_{ij}^2)(W)=2$, with all other characteristic numbers equal to $0$.
			\item $\alpha_{ij}\alpha_{kl}(W)=1$, with all other characteristic numbers equal to $0$.
		\end{enumerate}
	\end{thm}
	\begin{proof}
		Write $M=M_0\#r(S^3\times S^3)$ as before. For any $\gamma\in \pi_3(M_0)=\ker\{\pi_3(M)\to H_3\}$, Haefliger's theorem \cite{Hae61} gives a framed embedding $F:S^3\times D^3\hookrightarrow M_0-D^6\subset M$ representing $\gamma$. For any integers $\lambda,\mu\in\z$, Milnor's result \cite{Mi56} gives an element $\alpha\in\pi_3(\SO(4))$ with $p_1(\alpha)=2(2\lambda+\mu)$ and $ e(\alpha)=\mu$. To describe the mapping torus $M^F_\alpha$ of $\Tw(F,\alpha)\in \m(M)$, define \[F_e:S^3\times D^4=S^3\times D^3\times I\to M\times S^1,\ F_e(x,y,t)=(F(x,y),e^{i\frac{\pi}{2}t})\] Then $M^F_\alpha$ is the pushout
		\[\xymatrix{S^3\times S^3\ar[r]^{F_e|_{S^3\times S^3}\ \ \ \ \ \ \ \ \ }\ar[d]_{(x,y)\mapsto (\alpha(y)x,y) }&M\times S^1-F_e(S^3\times\mathring D^4)\ar[d]\\S^3\times D^4\ar[r]&M^F_\alpha}\]

		Write the disk bundle $D(E_\alpha)$ as the pushout
		\[\xymatrix{D^4\times S^3\ar[rr]^{(x,y)\mapsto (x,y)}\ar[d]_{(x,y)\mapsto (\alpha(y)x,y) }&&D^4\times D^4\ar[d]^{D_{\alpha+}}\\D^4\times D^4\ar[rr]^{D_{\alpha-}}&&D(E_\alpha)}\] The mapping torus $M^F_\alpha$ then admits a coboundary $W^F_\alpha$ given by the pushout
		\[\xymatrix{S^3\times D^4\ar[r]^{F_e\ \ }\ar[d]_{D_{\alpha+|_{S^3\times D^4}}}&M\times D^2\ar[d]\\D(E_\alpha)\ar[r]&W^F_\alpha}\]

		As $F$ is supported in $M_0-D^6$, we have $\Tw(F, \alpha)\in \KernM(M,D)$.
		Recall the bases $\{x_i\}$ and $\{y_i\}$ of $H^2$ and $H^4$ fixed above. Under the decomposition $H^4(B)\cong \Sym^2H^2\oplus H^4\oplus\z\{\bar p\}$, the generators are $x_ix_j, y_i,$ and $\bar{p} (i\leq j)$.
		Since $\Tw(F,\alpha)$ is supported in $M_0-D^6$, setting $U=\#_r(S^3\times S^3)-\mathring{D}^6$, we have $U\times S^1\subset M_\alpha^F$ and a natural splitting $H_4(M_\alpha^F)=i_*H_4(M)\oplus(H_3(U)\times[S^1]).$ We choose a good normal smoothing $g^B$ such that $g^B_*(H_3(U)\times[S^1])=0.$
		In particular, $Ker(g^{B*}:H^4B \to H^4M_{\alpha}^F)$ is generated by:
		$$x_ix_j-\sum_k a^k_{ij}y_k,\qquad \bar p-\sum_k b^ky_k,\quad i\leq j.$$

		We next study the homology of $W^F_\alpha$ in order to construct a coboundary $G^B: W^F_\alpha\to B$ of $g^B$.

		Suppose that $G^B$ is a coboundary of $g^B$. Since $(B,q_B)=(B_2\times K(H_4,4),q\circ \pr_1)$, the map $G^B$ is determined by its $B_2$ and $K(H_4,4)$ components. Obstruction theory gives a unique normal smoothing $G^{B}_1$ of $W$ in $(B_2,q)$ extending the $B_2$ component of $g^B$. Thus $G^B$ is determined by its $K(H_4,4)$ component, a homomorphism $G^{B}_2:H_4(W^F_\alpha)\to H_4$ making the following diagram commute.

		\[
		\xymatrix{
			H_4(M^F_\alpha) \ar[r]^{g^{B}_*} \ar[d] & H_4(B)=H_4(B_2)\oplus H_4 \\
			H_4(W^F_\alpha) \ar[ur]_{(G^{B}_{1*},G^{B}_{2*})} &
		}
		\]

		To determine the cup product structure of $W^F_\alpha$, set $W' = M\times D^2\cup D_{\alpha+}(D^4\times D^4)\subset W^F_\alpha$. This space is diffeomorphic to the cylinder over the surgery trace of $F$ and hence homotopy equivalent to $M\cup_{\gamma}e^4$. Under the identifications $H^2= H^2(W')= H^2(W^F_\alpha)$, the classes $\{x_i\}$ form a basis of each group.

		The inclusions \(i\), \(j\), \(k\), and \(l\) fit into the following diagram.
		\[
		\xymatrix{
			M \ar[r]^{i}\ar[d]^{k} & M^F_\alpha \ar[r]^j & W^F_\alpha\\
			W'\ar[urr]_l &&
		}
		\]

		Recall $d(\xi_i)$ and $\SK_2$ from Section~\ref{sk2}. We may assume that $\langle x_i,d(\xi_i)[S^2]\rangle=\delta_{ij}$. Since the inclusion induces a surjection $\pi_3(\SK_2)\to \pi_3(M_0)$, choose a preimage $\hat{\gamma}\in\pi_3(\SK_2)$ of $\gamma$ and set $c_{ij}=\Hopf(\hat\gamma,x_ix_j)$, where $\Hopf$ is defined in Section~\ref{gh}. Let $[F]\in H_4(W')$ be the image of a generator of $H_4(\Cone(\hat{\gamma}))$ under the natural map $\Cone(\hat{\gamma})\to \Cone(\gamma)\simeq W'$. Multiplying by $-1$ if necessary, we obtain $\langle x_ix_j, [F]\rangle = c_{ij}$. Let $[E_i]\in H_4(M)$ be Kronecker dual to $y_i\in H^4$. Then $k_*[E_i]$ and $[F]$ generate $H_4(W')$.

		We claim that \(j_*H_4(M^F_\alpha)=j_*i_*H_4\). Consider the diagram
		\widediag{\xymatrix{
				H_4(M^F_\alpha)\ar[r]\ar[d]&H_4(W^F_\alpha)\ar[d]\\
				H_4(M^F_\alpha,M\times S^1-S^3\times\mathring D^4)\ar[r]&H_4(W^F_\alpha,M\times D^2)
		}}

		Since the kernel of the right vertical map is \(j_*i_*H_4\), it suffices to show that the composite
		$H_4(M^F_\alpha)\to H_4(W^F_\alpha)\to H_4(W^F_\alpha,M\times D^2)$ is trivial.

		Let $[S_b]$ be the image of a generator of $H_4(D(E_{\alpha}))$ in $H_4(W^F_\alpha)$. A direct calculation shows that $H_4(W^F_\alpha,M\times D^2)\cong\z^2$ is generated by the images of $[S_b]$ and $l_*[F]$. It therefore suffices to show that $H_4(M^F_\alpha)\to H_4(M^F_\alpha,M\times S^1-S^3\times\mathring D^4)$ is zero. This map is given by intersection with $h_*\gamma$ and hence vanishes because $h_*[\gamma]=0\in H_3(M\times S^1)$.

		Thus $H_4(W^F_\alpha)$ is generated by $l_*k_*[E_i]$, $[S_b]$, and $l_*[F]$. Moreover, $\langle x_ix_j, l_*[F]\rangle = c_{ij}$ and $\langle x_ix_j, [S_b]\rangle = 0$.
		We now define the $B$-structure $G$ by sending $l_*k_*[E_i]$ to $[E_i]\in H_4\subset H_4(B)$ and both $[S_b]$ and $[F]$ to $0$.

		\widediag{\xymatrix@R=3em@C=2.6em{&&&B\ar[d]\\M\ar[urrr]\ar[r]&M^F_\alpha\ar[urr]_{g^B}\ar[r]&W^F_\alpha\ar[ur]_G\ar[r]&\BSO}}

		We next compute the intersection form of $W^F_\alpha$.
		\begin{lemma}\label{intersec_}
			Set $W=W^F_\alpha$ and write
			\[
			A_i:=j_*i_*[E_i]\qquad(1\leq i\leq b_2),\qquad
			S:=[S_b],\qquad
			\widehat F:=l_*[F].
			\]
			With respect to the basis
			\[
			(S,\widehat F,A_1,\dots,A_{b_2})
			\]
			of \(H_4(W)\), the intersection form of \(W\) is
			\[
			Q_W=
			\begin{pmatrix}
				\mu&1&0\\
				1&0&0\\
				0&0&0_{b_2}
			\end{pmatrix}.
			\]
		\end{lemma}
		\begin{proof}
			Let
			\[
			D:H^4(W,\partial W)\xrightarrow{\cong}H_4(W)
			\]
			denote the Lefschetz duality isomorphism, and let
			\[
			q^*:H^4(W,\partial W)\longrightarrow H^4(W)
			\]
			be the natural homomorphism. Recall that for \(P,Q\in H_4(W)\), we have
			$P\cdot Q=\left\langle q^*D^{-1}P,Q\right\rangle .$

			Consider the commutative diagram
			\[\xymatrix{H^3(M^F_\alpha)\ar[r]\ar[d]^{\cap[M^F_\alpha]}&H^4(W,M^F_\alpha)\ar[d]^D_=\ar[r]^{q^*}&H^4(W^F_\alpha)\\H_4(M^F_\alpha)\ar[r]^{j_*}&H_4(W^F_\alpha)&}\] It follows that $q^*D^{-1}A_i=(q^*D^{-1}j_*)i_*[E_i]=0$, and hence \[A_i\cdot H_4(W^F_\alpha)=\{0\}\]

			Since $W'$ is a cylinder over the surgery trace of $F$, the intersection form of $W'$ is trivial. By naturality of the cup and cap products, the intersection form of $W$ vanishes on $\im\{H_4(W')\to H^4(W)\}$. In particular, \[F\cdot F=0\]

			Let $T\subset W$ be a tubular neighborhood of the base sphere of $D(E_{\alpha})$, with Thom class $\Phi_T\in H^4(T,\partial T)\cong H^4(W,W-\mathring{T})$. Consider the diagram
			\[
			\xymatrix{
				H^4(W, W-\mathring(T)) \ar[r] \ar[d] & H^4(W, \partial W) \ar[d]^{q^*} \\
				H^4(W, M \times D^2) \ar[r]^{\gamma^*} & H^4(W)
			}
			\]
			Set $\Phi_A = \Phi_T|_{(W,M\times D^2)}$. Excision gives $H^4(W,M\times D^2)\cong H^4(D(E_{\alpha}),S(E_{\alpha})-S^3\times \mathring{D}^4)$. Let $\sigma = \gamma_*S$ and $\varphi = \gamma_*\widehat F$. A direct calculation gives
			\[\Phi_A(\sigma) = \mu,\qquad \Phi_A(\varphi) = 1.\]
			Since $\gamma^*\Phi_A$ equals $D^{-1}S$, we obtain
			\[S\cdot S = \mu, \qquad S\cdot \widehat F = 1.\]
		\end{proof}

		Let $e_i,e,f\in H^4(W^F_\alpha)$ be Kronecker dual to $j_*i_*[E_i]$, $[S_b]$, and $l_*[F]$, respectively, for $1\leq i\leq b_2$. The preceding calculation gives $x_ix_j = a_{ij}^ke_k+c_{ij}f$.

		To compute $\bar{p}(W)$, we use the Mayer--Vietoris sequence for the triple $(W,M\times D^2,D(E_\alpha))$. It gives
		\[\bar{p}(W)=\sum_k b^ke_k+(2\lambda+\mu)e+Af, \]
		where $A$ is an integer independent of $\alpha$ and $\gamma$. As in \cite{kervaire1963groups}, changing the framing $F$ by a generator of $\pi_3(\SO(3))=\z$ changes $A$ by $2$. Thus, for the chosen $B$-structure $G$ on $W^F_\alpha$, we have
		\[ \alpha_{ij}=c_{ij}f,\qquad \beta=(2\lambda+\mu)e+Af. \]

		By Lemma~\ref{intersec_}, $j^*D^{-1}[S_b]=\mu e+f$, $j^*D^{-1}[F]=e$, and $j^*D^{-1}[E_i]=0$. We may therefore choose the lifts $\hat{\alpha}_{ij}$ and $\hat{\beta}$ of $\alpha_{ij}$ and $\beta$ in $H^4(W,\partial W)$ as follows.
		\[
		\hat{\alpha}_{ij}=c_{ij}\bigl(D^{-1}[S_b]-\mu D^{-1}[F]\bigr),\qquad
		\hat{\beta}=A D^{-1}[S_b]+(2\lambda-A\mu+\mu)D^{-1}[F].
		\]

		The resulting characteristic numbers are
		\begin{align*}
			\langle\beta^2,[W,\partial W]\rangle&=A(2(2\lambda+\mu)-A\mu),\\
			\langle\beta\alpha_{ij},[W,\partial W]\rangle&=(2\lambda+\mu-A\mu)c_{ij},\\
			\langle\alpha_{ij}\alpha_{kl},[W,\partial W]\rangle&=-c_{ij}c_{kl}\mu.
		\end{align*}

		Theorem~\ref{mod8&2} gives $A(2(2\lambda+\mu)-A\mu)=0 \pmod 8$ for all $\lambda,\mu$. Thus $A$ is even, and varying $F$ realizes every even value.

		Since $A$ ranges over $2\z$ and $\lambda,\mu,c_{ij}$ range over $\z$, compositions of Dehn twists realize each of the following classes.
		\begin{enumerate}
			\item $\beta^2=8$, with all other characteristic numbers equal to $0$.
			\item $\beta\alpha_{ij}+\alpha_{ij}^2=2$, with all other characteristic numbers equal to $0$.
			\item $\alpha_{ij}\alpha_{kl}=1$, with all other characteristic numbers equal to $0$.
		\end{enumerate}
	\end{proof}
	We can now identify the image of $\KS$.
	\begin{thm}\label{Mth2}
		Both of the following subgroups are equal to $\im\KS$.
		\begin{enumerate}
			\item
			\begin{gather*}
				\mathcal{J}_1:=\{[z]\in \Gamma^2H_4(B_2)/\mathcal{L}_M:\\
				\langle xy(p_1-w^2-2xy),\ z\rangle\in 4\z\ ,\langle(p_1-w^2)^2,\ z\rangle\in 32\z ,\\
				\forall x,y,w\in H^2,\ \ w\equiv w_2\pmod 2\ \}
			\end{gather*}
			\item
			\begin{gather*}
				\mathcal{J}_2:=\{[z]\in \Gamma^2H_4(B_2)/\mathcal{L}_M:\\
				\langle x_ix_j(p_1-c^2-2x_ix_j),\ z\rangle\in 4\z\ ,\langle(p_1-c^2)^2,\ z\rangle\in 32\z \}
			\end{gather*}
		\end{enumerate}
	\end{thm}
	\begin{proof}
		By definition, Theorem~\ref{Mth22} gives $\mathcal{J}_2\subseteq \im \KS$. Theorem~\ref{mod8&2} then yields $\mathcal{J}_2\subseteq \im \KS\subseteq \mathcal{J}_1\subseteq \mathcal{J}_2$.
	\end{proof}

	\subsection{Computation of \texorpdfstring{$\Omega_8(B,q_B)_{\free}$}{the eighth bordism group modulo torsion}}\label{Omega8B}
	We prove Theorem~\ref{Mth}(3) by computing $\Omega_8(B,q_B)_{\free}$. By Lemma~\ref{injQ}, the forgetful map $h_{\Spin}:\Omega_8(B,q_B)_{\free}\to H_8(B)_{\free}$ is injective. Hence the pairing \[\Omega_8(B,q_B)_{\free}\times H^8(B)\to \z, \ \langle[N,f],\phi\rangle=\phi(f_*[N])\] is nondegenerate. We will exhibit a basis of $H^8(B;\mathbb{Q})$ that induces a unimodular pairing \[\Omega_8(B,q_B)_{\free}\times \z^{\rank H^8(B)}\to \z.\]

	Let $N$ be a closed $n$-manifold, let $\eta$ be a complex vector bundle over $N$, and let $d\in H^2(N)$ be a lift of $w_2(N)$. Hirzebruch's integrality theorem \cite[Theorem~26.1.1]{hirzebruch1966topological} gives \[\hat{A}(N,d,\eta):=\langle e^{\frac{1}{2}d}\cdot \operatorname{ch}\eta\cdot \hat{A}(TN),[N]\rangle\in\z\]
	Together with Wu's formula, this yields the following theorem, which proves the inclusion $\subset$ in Theorem~\ref{Mth}(3).
	\begin{thm}\label{Mth(3)(1)}
		For every $[N,f]\in \Omega_8(B,q_B)$, we have
		\[\langle xyz(x+y+z-w),\ f_*[N]\rangle\in 2\z ,\]
		\[\langle (p_1-w^2-2\alpha)\alpha,\ f_*[N]\rangle\in 4\z ,\]
		\[\langle e^{\frac{w}{2}}\hat A((1+p_1+p_2+\cdots)^{-1}),\ f_*[N]\rangle\in \z ,\]
		for all $x,y,z,w\in H^2,\ \alpha\in H^4$ with $w\equiv w_2\pmod 2$.
	\end{thm}
	Recall the choices of $\{x_i\}\subset H^2$, $\{y_i\}\subset H^4$, $c\in\{0,x_1\}$, and $\bar{p}\in H^4(B_2)$ in Section~\ref{dehn}. As in Section~\ref{B2}, these choices give the identification $(B,q_B)=(K(\z^{b_2},2)\times \BSpin\times K(\z^{b_2},4),\pr_c\circ \pr_1)$. For $[N,f]\in \Omega_8(B,q_B)$ and $x\in H^2$, let $L_f(x)$ be the complex line bundle over $N$ with $c_1(L_f(x))=f^*x$. Set
	\[A[N,f]:=\hat{A}(N,c,\underline{\mathbb{C}})\]
	\[A_i[N,f]:=\hat{A}(N,c,L_f(x_i))-\hat{A}(N,c,\underline{\mathbb{C}})\]
	\[A_{ij}[N,f]:=\hat{A}(N,c,L_f(x_i+x_j))-\hat{A}(N,c,\underline{\mathbb{C}}).\]

	If $M$ is spin, Theorem~\ref{Mth(3)(1)} gives the following three families of integer-valued characteristic numbers \[\Omega_8(B,q_B)\to \z.\]
	\begin{enumerate}
		\item A basis of $H^8(B_2;\mathbb{Q})$ is given by
		\[\Sign,\ A,\ \{A_i\}_i,\ \{A_{ij}\}_{i<j},\ \{x_i^3x_j\}_{i\neq j},\ \{\frac{x_i^2x^2_j}{2}\}_{i\leq j},\]
		\[\{\frac{(x_i+x_j+x_k)x_ix_jx_k}{2},x_ix_j^2x_k,x_ix_jx_k^2\}_{i<j<k},\ \{x_ix_jx_kx_l\}_{i<j<k<l}\]
		\item A basis of $\mathbb{Q}\{\bar{p}\}\otimes H^4\oplus\mathbb{Q}\otimes \Sym^2H^4$ is given by
		\[\{\frac{\bar{p}y_i+y^2_i}{2}\}_i, \quad \{y_iy_j\}_{i\leq j}\]
		\item A basis of $\mathbb{Q}\otimes \Sym^2H^2\otimes H^4$ is given by
		\[\{x_ix_jy_k\}_{1\leq i\leq j\leq b_2,1\leq k\leq b_2}\]
	\end{enumerate}

	If $M$ is nonspin, we likewise obtain three families of integer-valued characteristic numbers.
	\begin{enumerate}
		\item A basis of $H^8(B_2;\mathbb{Q})$ is given by
		\[\Sign,A,\{A_i\}_i,\{A_{ij}\}_{i<j},x_1^4,\{\frac{x_i^4-x_1x_i^3}{2},x_1x_i^3,\frac{x_1^2x_i^2-x_1^3x_i}{2},x_1^3x_i\}_{i\neq 1}, \]
		\[\{x_i^3x_j,x_ix_j^3,x_1^2x_ix_j,\frac{x_i^2x_j^2-x_1x_i^2x_j}{2},x_1x_i^2x_j,\frac{x_1x_i^2x_j-x_1x_ix_j^2}{2}\}_{1<i<j}, \]
		\[\{\frac{(x_1+x_i+x_j+x_k)x_ix_jx_k}{2},x_ix_j^2x_k,x_ix_jx_k^2\}_{1<i<j<k},\{x_ix_jx_kx_l\}_{i<j<k<l}\]
		\item A basis of $\mathbb{Q}\{\bar{p}\}\otimes H^4\oplus\mathbb{Q}\otimes \Sym^2H^4$ is given by
		\[\{\frac{\bar{p}y_i+y^2_i}{2}\}_i,\quad \{y_iy_j\}_{i\leq j}\]
		\item A basis of $\mathbb{Q}\otimes \Sym^2H^2\otimes H^4$ is given by
		\[\{x_ix_jy_k\}_{1\leq i\leq j\leq b_2,1\leq k\leq b_2}\]
	\end{enumerate}

	In either case, the three families together form a basis of $H^8(B;\mathbb{Q})$. We call this the \emph{good basis} and its elements \emph{good characteristic numbers}. The group $\Omega_8(B,q_B)_{\free}$ is dual to the lattice spanned by these numbers.
	\begin{thm}
		The map \[\Omega_8(B,q_B)_{\free}\to \z^{\rank H^8(B)}\] given by all the good characteristic numbers is surjective.
	\end{thm}
	\begin{proof}
		The choices of $\{x_i\}\subset H^2$, $\{y_i\}\subset H^4$, and $c\in\{0,x_1\}$ give the identification \[(B,q_B)=(K(\z^{b_2},2)\times \BSpin\times K(\z^{b_2},4),\pr_c\circ \pr_1)\] as in Section~\ref{B2}.

		Suppose first that $M$ is spin. A closed, simply connected spin $n$-manifold $N$ equipped with two families of cohomology classes $\{\hat{x}_i\}^{b_2}_{i=1}\subset H^2(N)$ and $\{\hat{y}_i\}^{b_2}_{i=1}\subset H^4(N)$ then defines a class $[N,f]\in \Omega_n(B,q_B)$ by requiring $f^*x_i=\hat{x}_i$ and $f^*y_i=\hat{y}_i$. Similarly, if $M$ is nonspin, a closed, simply connected $8$-manifold $N$ equipped with classes $\{\hat{x}_i\}^{b_2}_{i=1}\subset H^2(N)$ and $\{\hat{y}_i\}^{b_2}_{i=1}\subset H^4(N)$ such that $\hat{x}_1$ lifts $w_2(N)$ defines a class $[N,f]\in \Omega_n(B,q_B)$. For $[N,f]\in \Omega_*(B,q_B)$ and $[N',f']\in \Omega_*(B,q_B)$ with $N,N'$ simply connected, set \[[N,f]\times [N',f']:=[N\times N',F]\in \Omega_*(B,q_B)\] where $F$ is determined by $F^*x_i=(f\circ \pr_1)^*x_i+(f'\circ \pr_2)^*x_i$ and $F^*y_i=(f\circ \pr_1)^*y_i+(f'\circ \pr_2)^*y_i$.

		We construct classes in $\Omega_8(B,q_B)$ whose images under the map of good characteristic numbers form a basis of $\z^{\rank H^8(B)}$. For $M$ spin and nonspin, respectively, Tables~\ref{Omega8b2-spin} and~\ref{generatorsofOmega8nonspin} list the bordism classes detecting the first family. Tables~\ref{KZ4M} and~\ref{KZ4M'} give the classes detecting the other two families. The spin case generalizes Kreck's calculation for $b_2=1$ \cite[Theorem~10]{Kre18}. We use the following conventions.
		\begin{enumerate}
			\item The indices satisfy $1\leq i<j<k\leq b_2$ in Tables~\ref{KZ4M} and~\ref{Omega8b2-spin}, and $1<i<j<k\leq b_2$ in Tables~\ref{KZ4M'} and~\ref{generatorsofOmega8nonspin}. The tables give representative pairings. The remaining pairings follow by permuting the $x$- and $y$-markings independently while fixing $x_1$ in the nonspin case. In particular, mixed terms allow coincident $x$- and $y$-indices and, in the nonspin case, the marking $y_1$.
			\item The classes $\mathbb{H}P^2,\mathrm{Bott}\in \Omega_8(B,q_B)$ are represented by the spin manifolds $\mathbb{H}P^2,\mathrm{Bott}$ with trivial families of homology classes. The manifold $\mathrm{Bott}$ is the $8$-manifold obtained by gluing the connected sum of twenty-eight $E_8$-plumbings to an $8$-disk along their common boundary.
			\item Let $V^2_5$ be the hypersurface of degree $2$ in $\mathbb{C}P^5$. The Lefschetz hyperplane theorem gives $H^2(V^2_5)\cong\z$.
			\item Write $\mathbb{H}P^2_i\in\Omega_8(B,q_B)$ for the bordism class $[\mathbb{H}P^2,\iota_i]$ in which $\iota_i^*y_\alpha$ is $\delta_{i\alpha}$ times a generator of $H^4(\mathbb{H}P^2)$. Similarly, $\mathbb{C}P^3_i\in\Omega_6(B,q_B)$ denotes the class $[\mathbb{C}P^3,\iota_i]$ in which $\iota_i^*x_\alpha$ is $\delta_{i\alpha}$ times a generator of $H^2(\mathbb{C}P^3)$ and $\iota_i^*y_\alpha=0$. We define $S^2_i$, $S^4_i$, $\mathbb{C}P^2_i$, $\mathbb{C}P^4_i$, and $V^2_{5,i}$ analogously.
			\item The tables omit only the characteristic number $x_ix_jx_kx_l$, dual to the bordism class $S^2_i\times S^2_j\times S^2_k\times S^2_l$. Here $i< j< k< l$ if $M$ is spin and $1<i< j< k< l$ if $M$ is nonspin.
			\item Write $\mathbb{C}P^3_{ij}\in\Omega_6(B,q_B)$ for the bordism class $[\mathbb{C}P^3,\iota_{ij}]$ in which $\iota_{ij}^*x_\alpha$ is $\delta_{i\alpha}+\delta_{j\alpha}$ times a generator of $H^2(\mathbb{C}P^3)$ and $\iota_{ij}^*y_\alpha=0$. We define $\mathbb{C}P^2_{ij}$, $\mathbb{C}P^4_{ij}$, and $V^2_{5,ij}$ analogously.
			\item To define $X_{ij}\in\Omega_8(B,q_B)$, fix generators \(a\in H^2(\mathbb C P^3)\) and \(b\in H^2(S^2)\). Let $X_{ij}$ be the bordism class $[\mathbb{C}P^3\times S^2, f_{ij}]$ with $f_{ij}^*y_k = \delta_{ik}ab$ and $f_{ij}^*x_k = \delta_{jk}a$ for $i\leq j$.
			\item If $M$ is spin, then
	\[A=\frac{3\bar{p}^2+p_2}{1440},\qquad A_i=\frac{x_i^4-x_i^2\bar{p}}{24},\]
	\[A_{ij}=A_i+A_j+\frac{2(x_ix_j^3+x_i^3x_j)+3x_i^2x_j^2-x_ix_j\bar{p}}{12}.\]
			\item If $M$ is nonspin, then
	\[A=\frac{3\bar{p}^2+p_2-18x_1^2\bar{p}+12x_1^4}{1440},\qquad A_i=\frac{x_i^4+2x_1x_i^3+2x_1^2x_i^2+x_1^3x_i-\bar p x_i^2-x_1\bar p x_i}{24},\]
	\[A_{ij}=A_i+A_j+\frac{2x_i^3x_j+2x_ix_j^3+3x_i^2x_j^2+3x_1x_i^2x_j+3x_1x_ix_j^2+2x_1^2x_ix_j-x_ix_j\bar p}{12}.\]
			\item Consider a rank-$4$ complex vector bundle $E$ over $S^2$ with $c_1(E)=-x$, where $x$ generates $H^2(S^2)$. Let $\mathbb{P}(E)$ be the associated bundle of complex lines. Setting $h=c_1(\mathcal{O}_E(1))$, we obtain $H^*(\mathbb{P}(E))=\z[x,h]/(x^2,h^4-xh^3)$. For $1<i$, let $Y_i$ denote the bordism class $[\mathbb{P}(E),g_i]$ with $g_i^*x_1=x$ and $g_i^*x_i=h$, all remaining pullbacks of $x$- and $y$-classes being $0$. Similarly, for $1<i<j$, let $Y_{ij}$ denote the bordism class $[\mathbb{P}(E),g_{ij}]$ with $g_{ij}^*x_1=x$ and $g_{ij}^*x_i=g_{ij}^*x_j=h$.
			\item For $1<i$, let $T_i$ denote the bordism class $[\mathbb{C}P^2\times\mathbb{C}P^2,g_i]$, where $a,b$ are the generators from the two $\mathbb{C}P^2$ factors, $g_i^*x_1=a-b$, $g_i^*x_i=2a+b$, and all remaining pullbacks are $0$.
		\end{enumerate}

		\begin{table}[htbp]
			\centering
			\small
			\renewcommand{\arraystretch}{1.4}
			\begin{tabular}{|c|c|c|c|c|c|}
				\hline
				& $(\bar{p}y_i+y_i^2)/2$ & $y_i^2$ & $y_iy_j$ & $y_ix_j^2$ & $y_ix_jx_k$ \\
				\hline
				$\mathbb{H}P^2_i$ & 1 & 1 & 0 & 0 & 0 \\
				\hline
				$S_i^4\times S_i^4$ & 1 & 2 & 0 & 0 & 0 \\
				\hline
				$S_i^4\times S_j^4$ & 0 & 0 & 1 & 0 & 0 \\
				\hline
				$X_{ij}$ & 1 & 0 & 0 & 1 & 0 \\
				\hline
				$S_i^4\times S_j^2\times S_k^2$ & 0 & 0 & 0 & 0 & 1 \\
				\hline
			\end{tabular}
			\caption{Characteristic numbers of the second and third types in the spin case}
			\label{KZ4M}
		\end{table}

		\begin{table}[htbp]
			\centering
			\small
			\renewcommand{\arraystretch}{1.4}
			\begin{tabular}{|c|c|c|c|c|c|c|c|}
				\hline
				& $(\bar{p}y_i+y_i^2)/2$ & $y_i^2$ & $y_iy_j$ & $y_ix_j^2$ & $y_ix_jx_k$&$y_i x_1^2$&$y_i x_1 x_j$ \\
				\hline
				$\mathbb{H}P^2_i$ & 1 & 1 & 0 & 0 & 0 & 0 & 0 \\
				\hline
				$S_i^4\times S_i^4$ & 1 & 2 & 0 & 0 & 0 & 0 & 0 \\
				\hline
				$S_i^4\times S_j^4$ & 0 & 0 & 1 & 0 & 0 & 0 & 0 \\
				\hline
				$X_{ij}$ & 1 & 0 & 0 & 1 & 0 & 0 & 0 \\
				\hline
				$S_i^4\times S_j^2\times S_k^2$ & 0 & 0 & 0 & 0 & 1 & 0 & 0 \\
				\hline
				$\mathbb{C}P^2_1 \times S^4_i$ & 1 & 0 & 0 & 0 & 0 & 1 & 0 \\
				\hline
				$\mathbb{C}P^2_{1j} \times S^4_i$ & 1 & 0 & 0 & 1 & 0 & 1 & 1 \\
				\hline
			\end{tabular}
			\caption{Characteristic numbers of the second and third types in the nonspin case}
			\label{KZ4M'}
		\end{table}

	\end{proof}

	As in Theorem~\ref{Mth2}, we obtain two descriptions of the image.
	\begin{thm}\label{Mth3}
		The image of $h_\Omega:\Omega_8(B,q_B)_0\to H_8(B;\mathbb{Q})$ admits the following equivalent descriptions.
		\begin{enumerate}
			\item It is the free abelian group generated by the elements of the dual basis of the good basis other than $\Sign^\vee$, the element dual to $\Sign$.
			\item It is the group in Theorem~\ref{Mth}(3), namely
			\begin{gather*}
				\{V\in H_8(B)_{\free}:\ \langle xyz(x+y+z-w),\ V\rangle\in 2\z\ ,\langle(p_1-w^2-2\alpha)\alpha,\ V\rangle\in 4\z ,\\
				\langle e^{\frac{w}{2}}\hat A((1+p_1+p_2+\cdots)^{-1}),\ V\rangle \in \z ,\ \langle L((1+p_1+p_2+\cdots)^{-1}),\ V\rangle=0 ,\\
				\forall x,y,z,w\in H^2,\ \alpha\in H^4,\ \ w\equiv w_2\pmod 2\}
			\end{gather*}
		\end{enumerate}
	\end{thm}

	\section{Conjugation actions and homological stability}
	We have shown that $\m(M,D)/\Torelli(M,D)=\Aut^+(H^*)^{w_2,p_1}$ and $\Torelli(M,D)/\KernM(M,D)=H^3(M;S_M)$. Conjugation in $\m(M,D)/\KernM(M,D)$ therefore induces an action $\Aut^+(H^*)^{w_2,p_1}\curvearrowright H^3(M;S_M)$. We determine this action and the $\m(M,D)/\KernM(M,D)$-action on $\KernM(M,D)$ induced by conjugation in $\m(M,D)$. We then deduce homological stability for $\m(M,D)$ under connected sum with $S^3\times S^3$.
	\subsection{Conjugation actions}
	For $h\in \Aut^+(H^*)^{w_2,p_1}$, let $h_i:H_i\to H_i$ be the dual of the restriction of $h$ to $H^i$. By Theorem~\ref{AutH}, there exists $\hat{h}\in \m(M,D)$ such that $h_i=\hat{h}_*|_{H_i}$. By the description in Section~\ref{class-nks}, there is a unique $h_{B_2}\in \pi_0(\Aut(B_2,q))$ such that $g\circ \hat{h}$ and $h_{B_2}\circ g$ are equivalent normal $2$-smoothings in $(B_2,q)$. Proposition~\ref{haut} identifies $\pi_0(\Aut(B_2,q))$ with $\GL_\z(H_2)^{w_2}$. Under this identification, $h_{B_2}$ corresponds to $h|_{H_2}$ and is therefore determined by $h$.

	Let $g_f:M_f\to B_2$ be a compatible normal smoothing of $f\in \Torelli(M)$. The map $\hat{h}^{-1}\times \id:M\times I\to M\times I$ induces a map $[\hat{h}^{-1}\times \id]:M_{\hat{h}f\hat{h}^{-1}}\to M_f$. Consider the commutative diagram
	\[\xymatrix{M\ar[r]^{\hat{h}^{-1}}\ar[d]_{-\times\{0\}}&M\ar[d]_{-\times\{0\}}\ar[dr]^g&&\\M_{\hat{h}f\hat{h}^{-1}}\ar[r]^{[\hat{h}^{-1}\times \id]}&M_f\ar[r]^{g_f}&B_2\ar[r]^{h_{B_2}}&B_2}.\] Since $h_{B_2}\circ g\circ\hat{h}^{-1}$ and $g$ are equivalent normal smoothings, the composite along the bottom row is a compatible normal smoothing of $\hat{h}f\hat{h}^{-1}\in \Torelli(M)$.

	Since $h\in \Aut(H^*)^{w_2,p_1}$, the following diagram commutes.
	\[\xymatrix{H_4\ar[r]^{(p_1,\cup_*)\ \ \ \ \ }\ar[d]^{h_4}&\z\oplus \Gamma^2H_2\ar[d]^{1\oplus \Gamma^2h_2}\\H_4\ar[r]^{(p_1,\cup_*)\ \ \ \ \ }&\z\oplus \Gamma^2H_2}.\] Using Proposition~\ref{HB2}, identify $H_4(B_2)$ with a subgroup of $\z\oplus \Gamma^2H_2$. Then $(h_{B_2})_*:H_4(B_2)\to H_4(B_2)$ is the restriction of $1\oplus \Gamma^2h_2$ and induces an automorphism $[\Gamma^2h_2]$ of both $S_M$ and $\bar S_M$.

	Since $q\circ h_{B_2} =q$ and $g\circ \hat{h}\simeq h_{B_2}\circ g$, we have $h_{B_2}^* w_4=w_4$ and $(h_{B_2})_*g_*H_4=g_* H_4$. Hence $h_{B_2}$ induces an automorphism of $S_M=\ker\{w_{4*}:H_4(B_2)/g_* H_4\to \z_2\}$. We obtain the following description of the action.

	\begin{thm}\label{act}
		Conjugation in $\m(M,D)/\KernM(M,D)$ induces the following action of $\Aut^+(H^*)^{w_2,p_1}$ on $\Hom(H_3,S_M)$.
		\[ (h,\psi)\mapsto [\Gamma^2h_2]\circ \psi\circ h^{-1}_3 \]
	\end{thm}
	\begin{proof}
		The result follows from the commutativity of the diagram
		\widediag{\xymatrix{H_4\ar[d]^{h^{-1}}\ar[r]& H_4(M_{\hat{h}f\hat{h}^{-1}})\ar[d]^{(\hat{h}\times \id)^{-1}_*}\ar[r]&H_4(M\times I,M\times \partial I)\ar[d]^{(\hat{h}\times \id)^{-1}_*}\ar[r]&0\ar[d]\\
				H_4\ar[d]^{\id}\ar[r]& H_4(M_f)\ar[d]^{g_{f*}}\ar[r]&H_4(M\times I,M\times \partial I)\ar[d]^{\Var(f)}\ar[r]&0\ar[d]\\
				H_4\ar[d]^{h}\ar[r]& H_4(B_2)\ar[d]^{1\oplus \Gamma^2h_2}\ar[r]&\bar S_M\ar[d]^{[\Gamma^2h_2]}\ar[r]&0\ar[d]\\
				H_4\ar[r]& H_4(B_2)\ar[r]&\bar S_M\ar[r]&0}}
	\end{proof}

	Now take $\bar{h}\in \m(M,D)$ and set $h:=\rho_H\bar{h}\in \Aut(H^*)^{w_2,p_1}$. Let $h_B\in\pi_0(\Aut(B,q_B))$ be the element corresponding to $(h_{B_2},h_4)\in \pi_0(\Aut(B_2\times K(H_4,4),q\circ \pr_1))$. Then $h_B\circ g_B$ and $g_B\circ \bar{h}$ are equivalent normal $2$-smoothings in $(B,q_B)$.

	Under the K\"unneth identification of $H_4(B)$ with $H_4(B_2)\oplus H_4$, the following diagram commutes.
	\[\xymatrix{H_4(B_2)\oplus H_4\ar[r]^{\langle1,-g_*\rangle}\ar[d]^{h_{B*}}& H_4(B_2)\ar[d]^{1\oplus \Gamma^2h_2}\\H_4(B_2)\oplus H_4\ar[r]^{\langle1,-g_*\rangle}& H_4(B_2)}\]
	We therefore obtain the commutative diagram
	\[\xymatrix{\Omega_8(B,q_B)\ar[d]^{h_{B*}}\ar[r]^{h_\Omega}& H_8(B)\ar[d]^{h_{B*}}\ar[r]^{\ell_{M*}}&\Gamma^2H_4(B_2)\ar[d]^{\Gamma^2(1\oplus \Gamma^2h_2)}\\\Omega_8(B,q_B)\ar[r]^{h_\Omega}& H_8(B)\ar[r]^{\ell_{M*}}&\Gamma^2H_4(B_2)}\]
	Let $g^B_f:M_f\to B$ be a good normal smoothing of $f\in \KernM(M,D)$ and let $(W,G^B_f)$ be a $(B,q_B)$-coboundary of $(M_f,g^B_f)$ with $\Sign(W)=0$. As before, we have a commutative diagram
	\[\xymatrix{M\ar[r]^{\bar{h}^{-1}}\ar[d]_{-\times\{0\}}&M\ar[d]_{-\times\{0\}}\ar[ddr]^{g_B}&&\\M_{\bar{h}f\bar{h}^{-1}}\ar[r]^{[\bar{h}^{-1}\times \id]}&M_f\ar[dr]^{g^B_f}\ar[d]^{\partial W}&&\\&W\ar[r]^{G_f^B}&B\ar[r]^{h_B}&B}.\] By definition, the boundary of $(W,h_B\circ G^B_f)$ is a good normal smoothing of $\bar{h}f\bar{h}^{-1}\in \KernM(M,D)$. This proves the following theorem.

	\begin{thm}\label{act2}
		The conjugation action of $\m(M,D)/\KernM(M,D)$ on $\KernM(M,D)$ is given by
		\[\KS(\bar{h}f\bar{h}^{-1})=\Gamma^2(1\oplus \Gamma^2h_2)\circ \KS(f)\]
		In particular, this action factors through $\rho_H:\m(M,D)/\KernM(M,D)\to \Aut(H^{2*})^{w_2,p_1}$.
	\end{thm}

	\subsection{Homological stability under connected sum}
	In this subsection we may assume without loss of generality that $b_3(M)=0$. Write $M_r:=M\#r(S^3\times S^3)$, $\m_r:=\m(M_r,D)$, and $\KernM_r:=\KernM(M_r,D)$. Extension by the identity defines homomorphisms $\ExtId_r:\m_r\to \m_{r+1}$ via the inclusions $M_r-D^6\subset M_{r+1}$.

	\begin{thm}
		The system $\ExtId_r:\m_r\to \m_{r+1}$ satisfies homological stability. More precisely, for each $p$, the induced map $(\ExtId_r)_*:H_p(\m_r;\z)\to H_p(\m_{r+1};\z)$ is an isomorphism for all sufficiently large $r$.
	\end{thm}
	\begin{proof}
		By the definitions and Theorem~\ref{Mth}(2), the restriction $\ExtId_r:\KernM_r\to \KernM_{r+1}$ is an isomorphism. We may therefore identify $\KernM_0$ with $\KernM_r$. By definition, $S_{M_r}=S_M$.

		Let $\Lambda$ denote the standard symplectic lattice on $\z^2$, and let $\jmath_r:\Lambda^{\oplus r}\to \Lambda^{\oplus r+1}$ be the inclusion of the first $2r$ factors. Identify $H^3(M_r)$ with $\Lambda^{\oplus r}$ using the basis determined by the decomposition $M_r=M\#r(S^3\times S^3)$. Then $H^3(M_r;S_M)=(\Lambda\otimes S_M)^{\oplus r}$.

		Set $\Torelli^{\mathrm{ev}}_r:=\ker\{\rho_H:\m_r\to \Aut^+(H^{2*})^{w_2,p_1}\}$ and $G_r:=\Torelli^{\mathrm{ev}}_r/\KernM_r$. Theorem~\ref{AutH} and Proposition~\ref{sur-var} give the exact sequences \[0\to \Torelli^{\mathrm{ev}}_r\to \m_r\to \Aut^+(H^{2*})^{w_2,p_1}\to 0,\ \] \[0\to \KernM_0\to \Torelli^{\mathrm{ev}}_r\to G_r\to 0,\ \] \[0\to (\Lambda\otimes S_M)^{\oplus r}\to G_r\to \sympl(\Lambda^{\oplus r})\to 0.\ \]
		By construction, these sequences are compatible with $\ExtId_r$ and the homomorphisms induced by $\jmath_r$. By Theorems~\ref{act} and~\ref{act2}, the action $G_r\curvearrowright \KernM_0$ is trivial and $\sympl(\Lambda^{\oplus r})\curvearrowright (\Lambda\otimes S_M)^{\oplus r}$ is the standard action. The Leray--Serre spectral sequence and the universal coefficient theorem thus reduce the proof to homological stability for $G_r$.

		By the next lemma, for each $q$ the groups $\{H_q((\Lambda\otimes S_M)^{\oplus r}),(\jmath_r)_*\}$ form a central coefficient system of finite degree for $\sympl(\Lambda^{\oplus r})$ in the sense of \cite[p.~123]{CH87}. Hence \cite[Theorems~2.9, 3.2, and 4.3]{CH87} gives stability for $H_p(\sympl(\Lambda^{\oplus r});H_q((\Lambda\otimes S_M)^{\oplus r}))$. Applying the Leray--Serre spectral sequence again proves homological stability for $G_r$ and completes the proof.
	\end{proof}

	\begin{lemma} Let $T$ be a finitely generated abelian group and set $A:=\Lambda\otimes T$. Then $F_q:=\{H_q(A^{\oplus r}),(\jmath_r)_*\}$ is a central coefficient system of finite degree for $\sympl(\Lambda^{\oplus r})$.
	\end{lemma}
	\begin{proof}
		Let $\Delta$ denote the cokernel construction of \cite{CH87}. Functoriality of $H_q(-)$ implies that $F_q$ is central and split. Hence $\Delta^{(i)}(F_q)$ is also central. We proceed by induction on $q$ and $i$.

		Suppose that $F_p$ is a central coefficient system of finite degree for every $p<q$. The K\"unneth formula gives the following diagram of split short exact sequences compatible with the action of $\sympl(\Lambda^{\oplus r-1})$.
		\[\xymatrix@C=1.6em{0\ar[d]\ar[r]&\oplus_{p<q}(F_p)_{r-1}\otimes H_{q-p}(A)\ar[d]\ar[r]&(\Delta F_q)_{r-1}\ar[d]\ar[r]&\oplus_{p<q}\operatorname{Tor}((F_p)_{r-1}, H_{q-p-1}(A))\ar[d]\ar[r]&0\ar[d]\\
			0\ar[r]&\oplus_{p<q}(F_p)_{r}\otimes H_{q-p}(A)\ar[r]&(\Delta F_q)_{r}\ar[r]&\oplus_{p<q}\operatorname{Tor}((F_p)_{r}, H_{q-p-1}(A))\ar[r]&0
		}\] By the induction hypothesis on $p$, $\Delta F_q$ is split. Since the tensor product and $\operatorname{Tor}$ preserve split exact sequences, induction on $i$ gives

		\[\xymatrix@C=1.6em{0\ar[d]\ar[r]&\oplus_{p<q}(\Delta^{(i)}F_p)_{r-1}\otimes H_{q-p}(A)\ar[d]\ar[r]&(\Delta^{(i+1)}F_q)_{r-1}\ar[d]\ar[r]&\oplus_{p<q}\operatorname{Tor}((\Delta^{(i)}F_p)_{r-1}, H_{q-p-1}(A))\ar[d]\ar[r]&0\ar[d]\\
			0\ar[r]&\oplus_{p<q}(\Delta^{(i)}F_p)_{r}\otimes H_{q-p}(A)\ar[r]&(\Delta^{(i+1)}F_q)_{r}\ar[r]&\oplus_{p<q}\operatorname{Tor}((\Delta^{(i)}F_p)_{r}, H_{q-p-1}(A))\ar[r]&0
		}\]
		This proves the lemma.

	\end{proof}
	\section{Appendix}
	\subsection{Computations of homology groups}
	\begin{prop}\label{HK4} The following composite is an isomorphism.
		\[\xymatrix{\Sym^*H^4(K(\z^n,4))\ar[r]^\cup& H^*(K(\z^n,4))\ar[r]&H^*(K(\z^n,4))_{\free}}\]
	\end{prop}
	\begin{proof}
		By the K\"unneth formula, it suffices to consider $n=1$. Since $\mathbb{H}P^\infty=BS^3$, the map $\omega_H:\mathbb{H}P^\infty\to K(\z,4)$ representing the hyperplane class is a rational homotopy equivalence. Thus $\omega_H^*:H^*(K(\z,4))\to H^*(\mathbb{H}P^\infty)=\z[\omega_H]$ is surjective and becomes an isomorphism after tensoring with $\mathbb{Q}$. The proposition follows.
	\end{proof}

	\begin{prop}\label{HBSpin}
		The homology groups of $\BSpin$ in degrees $1$ through $8$ are as follows.
		\begin{enumerate}
			\item $H_1(\BSpin)=H_2(\BSpin)=H_3(\BSpin)=H_5(\BSpin)=H_7(\BSpin)=0$
			\item The following maps are isomorphisms.
			\[p_1:H_4(\BSpin)\to 2\z\]
			\[w_6:H_6(\BSpin)\to \z_2\]
			\[(p_1^2,p_1^2+4p_2):H_8(\BSpin)\to 4\z\oplus8\z.\]
		\end{enumerate}
	\end{prop}
	\begin{proof}
		By definition, $\BSpin$ is $3$-connected and $H_4(\BSpin)=\pi_4(\BSO)$. By \cite{kev}, $p_1:\pi_4(\BSO)\to \z$ sends a vector bundle over $S^4$ to twice the unique obstruction to its triviality. We thus obtain an isomorphism $p_1:H_4(\BSpin)\to 2\z$. Writing $\bar{p}_1:=\frac{p_1}{2}$ for the generator of $H^4(\BSpin)$, we have a fibration
		\[\xymatrix{B\mathrm{String}\ar[r]&\BSpin\ar[r]^{\bar{p}_1}&K(\z,4)}.\] Hence $H_i(\BSpin)=H_i(K(\z,4))$ for every $i\leq 7$.

		Eilenberg and Mac Lane \cite{EM} computed the following groups.
		\begin{center}
			\begin{tabular}{lccccccccc}
				\toprule
				$i$ & $0$ & $1$ & $2$ & $3$ & $4$ & $5$ & $6$&$7$&$8$ \\
				\midrule
				$H_i(K(\z,4))$ & $\z$ & $0$ & $0$ & $0$ & $\z$ & $0$ & $\z_2$&$0$&$\z\oplus\z_3$ \\
				\bottomrule
			\end{tabular}
		\end{center}

		Let $\iota_4\in H^4(K(\z,4))$ be a generator and $(\iota_4)_2$ its reduction modulo $2$. Identify $H^*(K(\z^2,2))$ with $\z[e_0,e_1]$. The map $e_0e_1:K(\z^2,2)\to K(\z,4)$ pulls $\Sq^2(\iota_4)_2$ back to the reduction modulo $2$ of $e^2_0e_1+e_0e^2_1$. Hence $\Sq^2(\iota_4)_2\neq 0$, so $H_6(K(\z,4))\to \z_2$ is an isomorphism. Wu's formula gives $w_6=\Sq^2w_4\in H^6(\BSpin;\z_2)$. It follows that $w_6:H_6(\BSpin)\to \z_2$ is an isomorphism, since $w_4$ is the reduction modulo $2$ of $\bar{p}_1$.

		Since $\bar{p}_1^2$ and $p_2$ both lift $w^2_4$, the map $(p_1^2,p_1^2+4p_2):H_8(\BSpin)\to 4\z\oplus8\z$ is well defined. By \cite{kev}, $p_2:H_8(B\mathrm{String})=\pi_8(B\mathrm{O})\to 6\z$ is an isomorphism. Since $B\mathrm{String}$ is $7$-connected, we may identify $H_i(B\mathrm{String})$ with $H_{i+1}(K(\z,4),\BSpin)$ for every $i\leq 8$. We obtain the following commutative diagram with exact rows.
		\[\xymatrix{&H_8(B\mathrm{String})\ar[r]\ar[d]_\cong^{(0,4p_2)}& H_8(\BSpin)\ar[r]\ar[d]^{(p_1^2,p_1^2+4p_2)}&H_8(K(\z,4))\ar[r]\ar[d]&0\ar[d]^=\\
			&\{0\}\oplus24\z\ar[r]^{\subset}&4\z\oplus8\z\ar[r]&4\z\oplus8\z/24\z\ar[r]&0}\]
		A diagram chase reduces the proof to surjectivity of $(p_1^2,p_1^2+4p_2):H_8(\BSpin)\to 4\z\oplus8\z$. This follows by considering $\gamma(\mathbb{H}^3)$ and $\gamma(\mathbb{H}^2)\times \gamma(\mathbb{H}^2)$, where $\gamma(\mathbb{H}^n)$ denotes the tautological line bundle over $\mathbb{H}P^{n-1}$.

	\end{proof}

	\subsection{Proof of Lemma~\ref{6-inj}}\label{p6-inj}
	By Proposition~\ref{HB2}, it suffices to prove that $h_{\Spin}:\Omega_6(B_2,q)\to H_6(B_2)$ is injective. Indeed, for every $[N,f]\in \Omega_6(B_2,q)$ we have $f^*w_6=w_6(TN^{\perp})=w_2^3(TN)=f^*w^3_2$, and the restriction of $w_6:H_6(B_2)\to \z_2$ to the torsion subgroup is an isomorphism.

	Choose a class $c\in H^2$ lifting $w_2$, and let $L_c$ be the complex line bundle over $K(H_2,2)$ with $c_1(L_c)=c$. As in Section~\ref{prc}, identify $(B_2,q)$ with $(\BSpin\times K(H_2,2),\pr_c)$. Let $\Th(L_c)$ denote the Thom space of $L_c$. The Pontryagin--Thom construction gives
	\[ \Omega_6(\BSpin\times K(H_2,2),\pr_c)=\widetilde{\Omega}^{\Spin}_8(\Th(L_c)) \]

	The natural transformation $h_{\Spin}:\Omega^{\Spin}_*(-)\to H_*(-\times \BSpin)$ sends $[N^n,g_N]\in \Omega^{\Spin}_n(X)$ to $g_{N*}[N]\in H_n(X\times \BSpin)$. We have the commutative diagram
	\widediag{\xymatrix{\widetilde{\Omega}^{\Spin}_{*+2}(\Th(L_c))\ar[r]^{h_{\Spin}}\ar[d]^{\text{Pontryagin--Thom}}&\widetilde{H}_{*+2} (\BSpin\wedge \Th(L_c))\ar[d]^{\text{Thom isomorphism}}\\\Omega_*(\BSpin\times K(H_2,2),\pr_c)\ar[r]^h&H_* (\BSpin\times K(H_2,2))}}

	As a natural transformation of generalized homology theories, $h_{\Spin}$ induces a map of spectra $H_{\Spin}:M\mathrm{Spin}\to H\z\wedge \BSpin_+$. Since the sphere spectrum $\mathbb{S}$ is rationally equivalent to $H\z$, the Thom isomorphism $\widetilde{H}_*(M\mathrm{Spin})=H_*(\BSpin)$ gives the following lemma.
	\begin{lemma}\label{injQ}
		The map $H_{\Spin}:M\mathrm{Spin}\to H\z\wedge \BSpin_+$ is a rational equivalence.
	\end{lemma}

	Let $\mathcal{F}$ be the homotopy fiber of $H_{\Spin}$. A direct calculation gives the following groups.
	\begin{center}
		\begin{tabular}{lccccccc}
			\toprule
			$i$ & $0$ & $1$ & $2$ & $3$ & $4$ & $5$ & $6$ \\
			\midrule
			$\mathcal{F}_i$ & $0$ & $\z_2$ & $\z_2$ & $\z_{24}$ & $0$ & $\z_2$ & $0$ \\
			$\Omega_i^{\Spin}$ & $\z$ & $\z_2$ & $\z_2$ & $0$ & $\z$ & $0$ & $0$\\
			$H_i(\BSpin)$ & $\z$ & $0$ & $0$ & $0$ & $\z$ & $0$ & $\z_2$ \\
			\bottomrule
		\end{tabular}
	\end{center}

	Since $H_7(\BSpin\times K(H_2,2))=0$, Lemma~\ref{6-inj} is equivalent to the vanishing statement $\mathcal{F}_8(\Th(L_c))=0$. To compute this group using the Atiyah--Hirzebruch spectral sequence, we first determine the differentials on page $2$,
	\begin{gather*}
		d^2_{*,1}:H_*(-;\mathcal{F}_1)\to H_{*-2}(-;\mathcal{F}_2)\\
		d^2_{*,2}:H_*(-;\mathcal{F}_2)\to H_{*-2}(-;\mathcal{F}_3)
	\end{gather*}
	As stable homology operations, these differentials are elements of the following groups,
	\begin{gather*}
		d^2_{*,1}\in [H\z_2,\Sigma^2H\z_2]=\z_2\{\Sq^2\}\\
		d^2_{*,2}\in [H\z_2,\Sigma^2H\z_{24}]=\z_2\{\rho^{24}_2\circ \Sq^2\}
	\end{gather*}
	where $\rho^{24}_2:\z_2\to\z_{24}$ is the inclusion.

	The fiber inclusion induces the identifications $\mathcal{F}_i=\Omega_i^{\Spin}=\Omega_i^{\Fr}=\pi^s_i$ for $i\in\{1,2\}$. Hence $d^2_{*,1}$ agrees with the corresponding differential for $\mathbb{S}$, which is $\Sq^2$ \cite[p.~115]{mosh}.
	\begin{rmk}
		For a spectrum $F$, the differential on page $2$ is determined by the following composite in its Whitehead tower.
		\[ \Sigma^kH\pi_k(F)\to F\langle k-1\rangle \to\Sigma^{k+2}H\pi_{k+1}(F) \]
	\end{rmk}

	Su \cite[Lemma~2.7]{DisSu} proved Lemma~\ref{6-inj} in the case $w_2=0,b_2=2$, which implies $\mathcal{F}_6(K(\z^2,2))=0$. The Atiyah--Hirzebruch spectral sequence for this group shows that $d^2_{*,2}$ is nonzero. Hence $d^2_{*,2}=\rho^{24}_2\circ \Sq^2$. A direct calculation using the next lemma completes the proof of Lemma~\ref{6-inj}.

	\begin{lemma}
		For $x\in \Hom(\z^m,\z_2)=H^2(K(\z^m,2);\z_2)$, set
		\begin{gather*}
			C^n_{\z^m}:=H^{2n}(K(\z^m,2);\z_2)\\
			\delta^n_{x}=\Sq^2(-)+x\cup-:C^n_{\z^m}\to C^{n+1}_{\z^m}.
		\end{gather*}
		Then $(C^*_{\z^m},\delta^*_{x})$ is a cochain complex with cohomology concentrated in degree $0$.
	\end{lemma}
	\begin{proof}
		Let $u_1,\ldots,u_m$ be the standard basis of $\z^m$. If $x\neq 0$, we may assume without loss of generality that $x(u_i)=[\delta^i_1]$.

		For $m=1$, let $x_1$ denote the class dual to $u_1$ modulo $2$. Then $C^n_{\z}=\z_2\{x_1^n\}$, with $\delta^n_{0}x_1^n=nx^{n+1}_1$ and $\delta^n_{x_1}x_1^n=(n+1)x^{n+1}_1$. The assertion follows in both cases.

		For arbitrary $m$, the Cartan formula gives
		\[ (C^*_{\z^m},\delta^*_{x})=(C^*_{\z^{m-1}},\delta^*_{x})\otimes(C^*_{\z},\delta^*_0), \]
		so the lemma follows by induction and the K\"unneth formula.
	\end{proof}

	\subsection{Proof of \texorpdfstring{Theorem~\ref{mod8&2}}{the congruences for the Kreck--Stolz invariant}}
	Recall that an element $u$ of a unimodular symmetric integral lattice
	$(V,b)$ is characteristic if $b(u,x)\equiv b(x,x)\pmod 2$ for all
	$x\in V$. Every such element satisfies
	\[
	b(u,u)\equiv \sigma(b)\pmod 8
	\]
	by \cite[Lemma~5.2]{milnor1973symmetric}. To apply this congruence to
	a manifold with boundary, we first determine when the intersection
	form modulo its radical is unimodular.

	Let $W$ be a compact oriented $4n$-manifold with boundary $\partial W$, and take
	all cohomology groups with $\mathbb{Z}$-coefficients unless otherwise
	stated.

	Let $j^*\colon H^{2n}(W,\partial W)\to H^{2n}(W)$ be the map induced by the inclusion.
	For an abelian group $G$, write $G_{\free}:=G/\operatorname{Tor}(G)$,
	and let
	\[
	j^*_{\free}\colon H^{2n}(W,\partial W)_{\free}\longrightarrow H^{2n}(W)_{\free}
	\]
	be the homomorphism induced by $j^*$.
	Poincar\'e--Lefschetz duality induces a perfect pairing
	\[
	d\colon H^{2n}(W,\partial W)_{\free}\times H^{2n}(W)_{\free}\longrightarrow \mathbb{Z},\qquad (x,a)\longmapsto \langle x\smile a,[W,\partial W]\rangle .
	\]

	This pairing induces a symmetric bilinear form on $H^{2n}(W,\partial W)_{\free}$ given by
	\[
	h(x,y)=\langle x\smile y,[W,\partial W]\rangle=d(x,j^*_{\free}y).
	\]
	Since the pairing $d$ is perfect, we have $\operatorname{rad}h=\ker j^*_{\free}$.
	Therefore, $h$ induces a
	symmetric nondegenerate form $\bar h$ on
	$H^{2n}(W,\partial W)_{\free}/\ker j^*_{\free}$. In particular,
	$\Sign(W)=\sigma(\bar h)$.

	\begin{prop}\label{intersectionform}
		The form $\bar h$ is unimodular if and only if
		$\im j^*_{\free}$ is a direct summand of
		$H^{2n}(W)_{\free}$.
	\end{prop}

	\begin{proof}
		Suppose that $\bar h$ is unimodular and that $\im j^*_{\free}$ is not a direct summand of $H^{2n}(W)_{\free}$.
		Applying the Smith normal form to
		$H^{2n}(W,\partial W)_{\free}/\ker j^*_{\free}\hookrightarrow H^{2n}(W)_{\free}$,
		we obtain primitive elements $\bar{x}\in H^{2n}(W,\partial W)_{\free}/\ker j^*_{\free}$ and $y\in H^{2n}(W)_{\free}$ such that $j^{*}_{\free}(x)=ky$ for some integer $k>1$ (where $x\in H^{2n}(W,\partial W)_{\free}$ is a lift of $\bar{x}$).
		Since $\bar h$ is unimodular, there exists $z\in H^{2n}(W,\partial W)_{\free}$ such that $\bar h(\bar{z},\bar{x})=1$.
		It follows that
		\[1=\bar h(\bar{z},\bar{x})=h(z,x)=d(z,j^{*}_{\free}x)=kd(z,y),\]
		a contradiction.

		Conversely, suppose that $\im j^*_{\free}$ is a direct summand of $H^{2n}(W)_{\free}$. Write $H^{2n}(W)_{\free}=\im j^*_{\free}\oplus A$ for some subgroup $A$.
		Given $f\in \Hom(H^{2n}(W,\partial W)_{\free}/\ker j^*_{\free},\mathbb{Z})\cong \Hom(\im j^*_{\free},\mathbb{Z})$, extend $f$ to $\tilde{f}\in \Hom(H^{2n}(W)_{\free},\mathbb{Z})$ by setting $\tilde{f}(A)=0$.
		By the unimodularity of $d$, there is an element $x\in H^{2n}(W,\partial W)_{\free}$ such that
		\[d(x,y)=\tilde{f}(y),\quad \forall y\in H^{2n}(W)_{\free}.\]
		We claim that $\bar{h}(\bar{x},\bar{z})=f(\bar{z})$ for every $\bar{z}\in H^{2n}(W,\partial W)_{\free}/\ker j^*_{\free}$.
		Indeed, for each such $\bar z$, we have
		\[f(\bar{z})=\tilde{f}(j^*_{\free}z)=d(x,j^*_{\free}z)=h(x,z)=\bar{h}(\bar{x},\bar{z}).\]
	\end{proof}

	We now return to the proof of Theorem~\ref{mod8&2}. Let $f\in \KernM(M,D)$ and let $(W,G_f^B)$ be a
	$B$-coboundary of a good normal smoothing
	$(M_f,g_f^B)$ with $\Sign(W)=0$.
	By the Wang sequence, $H^4(M_f)$ is torsion-free. The long exact sequence of the pair $(W,M_f)$ therefore shows that $(W,M_f)$ satisfies the hypothesis of Proposition~\ref{intersectionform}.

	Since $G^{B*}_f\ell_M^*\frac{p_1-c^2}{2}|_{M_f}=0$,
	there exists $\hat{\beta}\in H^4(W,M_f)$ such that $j^*\hat{\beta}=G^{B*}_f\ell_M^*\frac{p_1-c^2}{2}$.
	Since $G^{B*}_f\ell_M^*\frac{p_1-c^2}{2}=v_4(W)\pmod 2$, for every $x\in H^4(W,M_f)$ we have
	\begin{align*}
		\langle \hat{\beta} x,[W,M_f]\rangle &\equiv \langle v_4(W) \cdot x,[W,M_f]\rangle \\
		&\equiv \langle x\cdot x,[W,M_f]\rangle \pmod 2\\
	\end{align*}
	Thus the characteristic element congruence gives
	\[
	\langle \hat{\beta}^2,[W,M_f]\rangle = \sigma(\bar h) = \Sign(W)=0\pmod 8
	.\]

	\section{The case \texorpdfstring{$b_2=1$}{b2=1}}\label{examples}
	Suppose that $b_2(M)=1$. In this case our method recovers the results of Kreck and Su \cite{KreSu}. By Theorem~\ref{Mth}, it suffices to compute the lattice $\mathcal{L}_M$ or, equivalently, to evaluate $\KS$ on $\Omega_8(B,q_B)$. Section~\ref{Omega8B} describes a basis of the dual of $\Omega_8(B,q_B)_{\free}$ in terms of characteristic numbers.
	We illustrate the calculation with one example.
	In the spin case, we have
	\begin{align*}
		\beta^2&=\bar p^2-2\sum \bar pb^ky_k+\sum b^ib^jy_jy_i\\
		&=\bar p^2-2\sum b^k(\bar py_k+y_k^2)+\sum ((b^k)^2+2b^k)y_k^2+\sum_{i<j}2b^ib^jy_jy_i
	\end{align*}
	If $x\in \Omega_8(B,q_B)_{\free}$ is dual to $y_k^2$, then $\beta^2(x) = (b^k)^2+2b^k$.
	Table~\ref{b2=1} gives the lattice $\mathcal{L}_M$ in the spin case.
	\begin{table}[htbp]
		\centering
		\scalebox{1}{
			\setlength{\extrarowheight}{1pt}
			\renewcommand{\arraystretch}{1.5}
			\begin{tabular}{|c|c|c|c|}
				\hline
				& $\beta^2/8$ & $(\beta\alpha_{11}+\alpha_{11}^2)/2$ & $\alpha_{11}^2$ \\
				\hline
				$A$ & $28$ & $0$ & 0 \\
				\hline
				$A_1$ & $0$ & $-12$ & 0 \\
				\hline
				$x_1^4/2$ & $0$ & $2$ & 2 \\
				\hline
				$(\bar py_1+y_1^2)/2$ & $-b^1/2$ & $-a_{11}^1$ & 0 \\
				\hline
				$y_1^2$ & $((b^1)^2+2b^1)/8$ & $a_{11}^1(b^1+a_{11}^1+1)/2$ & $(a_{11}^1)^2$ \\
				\hline
				$y_1x_1^2$ & $0$ & $-(b^1+2a_{11}^1)/2$ & $-2a_{11}^1$ \\
				\hline
			\end{tabular}
		}
		\caption{The lattice $\mathcal{L}_M$ for $b_2(M)=1$ in the spin case}
		\label{b2=1}
	\end{table}

	Table~\ref{b2=1_nonspin} gives the lattice $\mathcal{L}_M$ in the nonspin case.
	\begin{table}[htbp]
		\centering
		\scalebox{1}{
			\setlength{\extrarowheight}{1pt}
			\renewcommand{\arraystretch}{1.5}
			\begin{tabular}{|c|c|c|c|}
				\hline
				& \(\beta^2/8\) & \((\beta\alpha_{11}+\alpha_{11}^2)/2\) & \(\alpha_{11}^2\) \\
				\hline
				\(A\) & \(28\) & \(0\) & 0 \\
				\hline
				\(A_1\) & \(-5\) & \(-6\) & 0 \\
				\hline
				\(x_1^4\) & \(1\) & \(2\) & 1 \\
				\hline
				\((\bar{p}y_1+y_1^2)/2\) & \(-b^1/2\) & \(-a_{11}^1\) & 0 \\
				\hline
				\(y_1^2\) & \(((b^1)^2+2b^1)/8\) & \(a_{11}^1(a_{11}^1+b^1+1)/2\) & \((a_{11}^1)^2\) \\
				\hline
				\(y_1x_1^2\) & \(0\) & \(-(b^1+2a_{11}^1)/2\) & \(-2a_{11}^1\) \\
				\hline
			\end{tabular}
		}
		\caption{The lattice $\mathcal{L}_M$ for $b_2(M)=1$ in the nonspin case}
		\label{b2=1_nonspin}
	\end{table}

	\begin{sidewaystable}[htbp]
		\centering
		\scalebox{0.6}{
			\setlength{\extrarowheight}{1pt}    
			\renewcommand{\arraystretch}{1.5}   

			\begin{tabular}{|c|c|c|c|c|c|c|c|c|c|c|c|c|c|c|c|c|c|c|c|c|c|c|c|}
				\hline
				& Sign & $A$ & $A_i$ & $A_j$ & $A_k$ & $A_{ij}$ & $A_{ik}$ & $A_{jk}$ & $x_i^4/2$ & $x_j^4/2$ & $x_k^4/2$ & $x_i^3x_j$ & $x_i^3x_k$ & $x_j^3x_i$ & $x_j^3x_k$ & $x_k^3x_i$ & $x_k^3x_j$ & $x_i^2x_j^2/2$ & $x_i^2x_k^2/2$ & $x_j^2x_k^2/2$ & $\frac{(x_i+x_j+x_k)x_ix_jx_k}{2}$ & $x_j^2x_ix_k$ & $x_k^2x_ix_j$ \\
				\hline
				$\mathbb{H}P^2$ & 1 & & & & & & & & & & & & & & & & & & & & & & \\
				\hline
				$\mathrm{Bott}$ & -224 & 1 & & & & & & & & & & & & & & & & & & & & & \\
				\hline
				$S^2_i\times S^2_i\times S^2_i\times S^2_i$ & & & 1 & & & 1 & 1 & & 12 & & & & & & & & & & & & & & \\
				\hline
				$S^2_j\times S^2_j\times S^2_j\times S^2_j$ & & & & 1 & & 1 & & 1 & & 12 & & & & & & & & & & & & & \\
				\hline
				$S^2_k\times S^2_k\times S^2_k\times S^2_k$ & & & & & 1 & & 1 & 1 & & & 12 & & & & & & & & & & & & \\
				\hline
				$S^2_i\times S^2_i\times S^2_i\times S^2_j$ & & & & & & 1 & & & & & & 6 & & & & & & & & & & & \\
				\hline
				$S^2_i\times S^2_i\times S^2_i\times S^2_k$ & & & & & & & 1 & & & & & & 6 & & & & & & & & & & \\
				\hline
				$S^2_j\times S^2_j\times S^2_j\times S^2_k$ & & & & & & & & 1 & & & & & & & 6 & & & & & & & & \\
				\hline
				$V_{5,i}^2$ & 2 & & & & & & & & 1 & & & & & & & & & & & & & & \\
				\hline
				$V_{5,j}^2$ & 2 & & & & & & & & & 1 & & & & & & & & & & & & & \\
				\hline
				$V_{5,k}^2$ & 2 & & & & & & & & & & 1 & & & & & & & & & & & & \\
				\hline
				$\mathbb{C}P^3_i\times S^2_j$ & & & & & & & & & & & & 1 & & & & & & & & & & & \\
				\hline
				$\mathbb{C}P^3_i\times S^2_k$ & & & & & & & & & & & & & 1 & & & & & & & & & & \\
				\hline
				$\mathbb{C}P^3_j\times S^2_i$ & & & & & & & & & & & & & & 1 & & & & & & & & & \\
				\hline
				$\mathbb{C}P^3_j\times S^2_k$ & & & & & & & & & & & & & & & 1 & & & & & & & & \\
				\hline
				$\mathbb{C}P^3_k\times S^2_i$ & & & & & & & & & & & & & & & & 1 & & & & & & & \\
				\hline
				$\mathbb{C}P^3_k\times S^2_j$ & & & & & & & & & & & & & & & & & 1 & & & & & & \\
				\hline
				$V_{5,ij}^2$ & 2 & & & & & 1 & & & 1 & 1 & & 2 & & 2 & & & & 1 & & & & & \\
				\hline
				$V_{5,ik}^2$ & 2 & & & & & & 1 & & 1 & & 1 & & 2 & & & 2 & & & 1 & & & & \\
				\hline
				$V_{5,jk}^2$ & 2 & & & & & & & 1 & & 1 & 1 & & & & 2 & & 2 & & & 1 & & & \\
				\hline
				$S^2_i\times S^2_i\times S^2_j\times S^2_k$ & & & & & & & & & & & & & & & & & & & & & 1 & & \\
				\hline
				$\mathbb{C}P^3_{ij}\times S^2_k$ & & & & & & & & & & & & & 1 & & 1 & & & & & & 1 & 1 & \\
				\hline
				$\mathbb{C}P^3_{ik}\times S^2_j$ & & & & & & & & & & & & 1 & & & & & 1 & & & & 1 & & 1 \\
				\hline
			\end{tabular}
		}
		\caption{Generators of $\Omega_8(B,q_B)$, spin case} 
		\label{Omega8b2-spin}
	\end{sidewaystable}
	\begin{sidewaystable}[htbp]
		\centering
		\scalebox{0.55}{
			\setlength{\extrarowheight}{1pt}
			\setlength{\tabcolsep}{3pt}
			\renewcommand{\arraystretch}{1.5}

			\begin{tabular}{|c|c|c|c|c|c|c|c|c|c|c|c|c|c|c!{\vrule width 1.2pt}c|c|c|c|c|c|c!{\vrule width 1.2pt}c|c|c|c|c|c|}
				\hline
				& $\Sign$ & $A$ & $A_i$ & $A_j$ & $A_{ij}$ & $x_1^4$ & $\frac{x_i^4-x_1x_i^3}{2}$ & $\frac{x_j^4-x_1x_j^3}{2}$ & $x_i^3x_1$ & $x_i^3x_j$ & $x_j^3x_1$ & $x_j^3x_i$ & $\frac{x_i^2x_j^2-x_1x_i^2x_j}{2}$ & $x_1^2x_ix_j$ & $A_1$ & $A_{1i}$ & $A_{1j}$ & $x_1^3x_i$ & $x_1^3x_j$ & $\frac{x_1^2x_i^2-x_1^3x_i}{2}$ & $\frac{x_1^2x_j^2-x_1^3x_j}{2}$ & $x_1x_i^2x_j$ & $\frac{x_1x_i^2x_j-x_1x_ix_j^2}{2}$ & $x_1x_ix_jx_k$ & $\frac{(x_1+x_i+x_j+x_k)x_ix_jx_k}{2}$ & $x_ix_j^2x_k$ & $x_ix_jx_k^2$ \\
				\hline
				$\mathbb{H}P^2$ & 1 & & & & & & & & & & & & & & & & & & & & & & & & & & \\
				\hline
				$\mathrm{Bott}$ & -224 & 1 & & & & & & & & & & & & & & & & & & & & & & & & & \\
				\hline
				$S^2_i\times S^2_i\times S^2_i\times S^2_i$ & & & 1 & & 1 & & 12 & & & & & & & & & 1 & & & & & & & & & & & \\
				\hline
				$S^2_j\times S^2_j\times S^2_j\times S^2_j$ & & & & 1 & 1 & & & 12 & & & & & & & & & 1 & & & & & & & & & & \\
				\hline
				$S^2_i\times S^2_i\times S^2_i\times S^2_j$ & & & & & 1 & & & & & 6 & & & & & & & & & & & & & & & & & \\
				\hline
				$\mathbb{C}P^4_1$ & 1 & & & & & 1 & & & & & & & & & & & & & & & & & & & & & \\
				\hline
				$V_{5,i}^2$ & 2 & & & & & & 1 & & & & & & & & & & & & & & & & & & & & \\
				\hline
				$V_{5,j}^2$ & 2 & & & & & & & 1 & & & & & & & & & & & & & & & & & & & \\
				\hline
				$Y_i$ & & & & & & & & & 1 & & & & & & & & & & & & & & & & & & \\
				\hline
				$\mathbb{C}P^3_i\times S^2_j$ & & & & & & & & & & 1 & & & & & & & & & & & & & & & & & \\
				\hline
				$Y_j$ & & & & & & & & & & & 1 & & & & & & & & & & & & & & & & \\
				\hline
				$\mathbb{C}P^3_j\times S^2_i$ & & & & & & & & & & & & 1 & & & & & & & & & & & & & & & \\
				\hline
				$V_{5,ij}^2$ & 2 & & & & 1 & & 1 & 1 & & 2 & & 2 & 1 & & & & & & & & & & & & & & \\
				\hline
				$\mathbb{C}P^2_1\times S^2_i\times S^2_j$ & & & & & & & & & & & & & & 1 & & & & & & & & & & & & & \\
				\noalign{\hrule height 1.2pt}
				$\mathbb{C}P^2_1\times\mathbb{C}P^2_1$ & 1 & & & & & 6 & & & & & & & & & 1 & 1 & 1 & & & & & & & & & & \\
				\hline
				$T_j$ & 1 & & & & & 6 & & 15 & & & -6 & & & & 1 & 1 & & & 3 & & -3 & & & & & & \\
				\hline
				$T_i$ & 1 & & & & & 6 & 15 & & -6 & & & & & & 1 & & 1 & 3 & & -3 & & & & & & & \\
				\hline
				$\mathbb{C}P^4_{1i}$ & 1 & & & & & 1 & & & 1 & & & & & & & 1 & & 1 & & & & & & & & & \\
				\hline
				$\mathbb{C}P^4_{1j}$ & 1 & & & & & 1 & & & & & 1 & & & & & & 1 & & 1 & & & & & & & & \\
				\hline
				$\mathbb{C}P^2_1\times S^2_i\times S^2_i$ & & & & & & & & & & & & & & & & 1 & & & & 1 & & & & & & & \\
				\hline
				$\mathbb{C}P^2_1\times S^2_j\times S^2_j$ & & & & & & & & & & & & & & & & & 1 & & & & 1 & & & & & & \\
				\noalign{\hrule height 1.2pt}
				$Y_{ij}$ & & & & & 1 & & & & 1 & 1 & 1 & 1 & & & & & & & & & & 1 & & & & & \\
				\hline
				$\mathbb{C}P^2_{1j}\times S^2_i\times S^2_i$ & & & & & 1 & & & & & & & & & & & 1 & & & & 1 & & 2 & 1 & & & & \\
				\hline
				$\mathbb{C}P^2_{1i}\times S^2_j\times S^2_k$ & & & & & & & & & & & & & & & & & & & & & & & & 1 & 1 & & \\
				\hline
				$S^2_i\times S^2_i\times S^2_j\times S^2_k$ & & & & & & & & & & & & & & & & & & & & & & & & & 1 & & \\
				\hline
				$(\mathbb{C}P^3_{ij}-\mathbb{C}P^3_{i}-\mathbb{C}P^3_{j})\times S^2_k$ & & & & & & & & & & & & & & & & & & & & & & & & & 1 & 1 & \\
				\hline
				$(\mathbb{C}P^3_{ik}-\mathbb{C}P^3_{i}-\mathbb{C}P^3_{k})\times S^2_j$ & & & & & & & & & & & & & & & & & & & & & & & & & 1 & & 1 \\
				\hline
			\end{tabular}
		}
		\caption{Generators of $\Omega_8(B,q_B)$, nonspin case}
		\label{generatorsofOmega8nonspin}
	\end{sidewaystable}

	\begin{ack}
		We thank our joint advisor, Yang Su, for his guidance and support throughout this work. This research was supported by the National Natural Science Foundation of China (grant 12471069) and the Beijing Natural Science Foundation (grant 1262024). AI tools were used solely for language polishing and error checking. No content was originally generated by AI.
	\end{ack}

	\clearpage
	\bibliographystyle{alpha}
	\bibliography{references}

\end{document}